\documentclass[11pt]{amsart}
\usepackage[english]{babel}
\usepackage[letterpaper,margin=1.13in]{geometry}
\usepackage{amsmath,amssymb,amsthm,aliascnt}
\usepackage[colorlinks=true,allcolors=blue]{hyperref}
\numberwithin{equation}{section}
\newtheorem{theorem}{Theorem}[section]
\newaliascnt{lemma}{theorem}
\newtheorem{lemma}[lemma]{Lemma}\aliascntresetthe{lemma}
\newaliascnt{proposition}{theorem}
\newtheorem{proposition}[proposition]{Proposition}\aliascntresetthe{proposition}
\newaliascnt{corollary}{theorem}
\newtheorem{corollary}[corollary]{Corollary}\aliascntresetthe{corollary}
\theoremstyle{remark}
\newaliascnt{remark}{theorem}
\newtheorem{remark}[remark]{Remark}\aliascntresetthe{remark}

\newcommand{\R}{\mathbb R}\newcommand{\T}{\mathbb T}\newcommand{\Z}{\mathbb Z}
\newcommand{\N}{\mathbb N}\newcommand{\W}{\mathcal W}
\newcommand{\Dom}{\operatorname{Dom}}
\newcommand{\av}[1]{\langle #1\rangle_{\rm av}}\newcommand{\supp}{\operatorname{supp}}
\newcommand{\Cb}[1]{C_b^{#1}}\newcommand{\uloc}{L^2_{\rm uloc}}\newcommand{\op}{\mathrm{op}}
\newcommand{\leanrepo}{https://github.com/wybwyb1/Global-wellposedness-for-nonlinear-dispersive-equation-with-non-decaying-initial-data}

\title[Benjamin--Ono with non-decaying initial data]{Global well-posedness of the Benjamin--Ono equation with non-decaying initial data}
\author{Yubo Wang}
\address{Sino-Danish College, University of Chinese Academy of Sciences, Beijing 100049, China}
\email{wangyubo22@mails.ucas.ac.cn}
\begin{document}
\begin{abstract}
We establish global well-posedness for the real Benjamin--Ono equation on the line for smooth bounded initial data with all derivatives bounded ($C_b^\infty$), without decay or recurrence assumptions, together with polynomial bounds on bounded spatial derivatives, quantitative spatial locality, and preservation of Bohr almost periodicity. In the quasi-periodic setting, we prove global well-posedness with joint continuity in the data and frequencies in phase $H^s(\T^\nu)$ for integers $s>\nu/2+10$, including resonant frequencies. Finally, we study the long-time asymptotic behavior: for suitable fixed Liouville frequencies, arbitrarily small analytic data yield time orbits that are not precompact even in phase $L^2$.
\end{abstract}
\maketitle
\section{Introduction}

We study the real Benjamin--Ono equation
\begin{equation}\label{eq:bo}
 \partial_tu=H\partial_x^2u-\partial_x(u^2),\qquad u(0)=f,
\end{equation}
on the line. The equation was introduced by Benjamin \cite{benjamin1967internal} and Ono \cite{ono1975algebraic} as a model for long internal waves in deep stratified fluids, and it is completely integrable on the line and on the circle \cite{fokas1983inverse,coifman1990scattering,gerard2021integrability}. Our concern is the Cauchy problem for smooth bounded data that need not decay at infinity and need not be periodic or almost periodic. More precisely, we work first with the Fr\'echet space
\[
 C_b^\infty(\mathbb R)=\{f\in C^\infty(\mathbb R):\partial_x^j f\in L^\infty(\mathbb R)\text{ for every }j\ge0\},
\]
endowed with the seminorms $\|f\|_{C_b^m}=\sum_{j=0}^m\|\partial_x^jf\|_{L^\infty}$. We also obtain a finite-regularity result for $W^{6,\infty}(\mathbb R)$ data.

The equation has a mature well-posedness theory in Sobolev spaces on the line and on the circle. Early energy and compactness arguments gave local and global well-posedness for $H^s$ with $s>3/2$ \cite{saut1979generalizations,iorio1986cauchy,abdelouhab1989nonlocal,ponce1991global}. Gauge transformations and Strichartz estimates then lowered the line threshold to $H^s$, $s>-1/2$ \cite{tao2004global,burq2008wellposed,ionescu2007global,killip2024sharp}; see also \cite{molinet2012cauchy} for a simplified $L^2$ argument and unconditional uniqueness. On the circle, complete integrability and Birkhoff coordinates yield global well-posedness for $s>-1/2$, ill-posedness at and below $-1/2$, and almost periodicity in time \cite{gerard2021integrability,gerard2023sharp}; see also \cite{molinet2008periodic} for an earlier $L^2$ result. These theories use global norms adapted to decaying or periodic data. For a bounded profile with no recurrence assumption, neither setting directly supplies a uniform estimate on a fixed physical interval. A long-circle approximation does not by itself resolve the issue: the normalized $L^2$ norm of a fixed localized profile tends to zero as the period grows, while the unnormalized mass of a non-decaying profile may grow without bound. Thus the usual global conservation laws do not give the local control needed to pass to the line.

The point of the argument is to retain the periodic Lax structure while localizing it before taking the long-period limit. On a circle of period $P$, let $h=2\pi/P$, let $\mathcal H=L_+^2$ be the Hardy space, and define
\[
 T_bF=\Pi(bF),\qquad D_x=-i\partial_x,\qquad L_u=D_x-T_u.
\]
The periodic Lax pair \cite{gerard2021integrability} transports the powers $L_u^m1$. Instead of using only their global means and norms, we test them against the normalized Hardy kernel
\[
 g_{x_0,\tau}(x)=\frac{\sqrt{1-e^{-2h\tau}}}
 {1-e^{-h\tau}e^{ih(x-x_0)}},\qquad \tau\ge1.
\]
The kernel is concentrated near $x_0$ on spatial scale $\tau$. The conjugated-shift identity for the periodic Lax flow \cite{gerard2023explicit} turns these localized tests into estimates at time zero. Their derivative losses are compensated by the resolvent factor $(1-e^{-h\tau})^{-1}$, uniformly when $h\tau\le1$. A Toeplitz--Poisson identity then recovers the real potential from one Toeplitz action. This gives period-independent local bounds without assuming a uniform global mass bound.

The passage from periodic approximants to a solution on $\mathbb R$ requires a separate locality estimate. If two initial profiles agree on an interval of radius $R$, a cutoff energy estimate for their difference, followed by a second localization step and local interpolation, gives decay at the center as $R\to\infty$. This yields convergence of long-circle solutions on compact sets, uniqueness in the stated classical class, and continuity of the resulting flow. The same comparison also gives stability in the uniform norm and quantitative spatial locality.

For quasi-periodic data, physical derivatives alone do not control phase derivatives: the multiplier $\omega\cdot n$ may be arbitrarily small or vanish. We therefore compare phase families through their physical restrictions on expanding windows. The spatial comparison estimate gives a summable error for the first phase derivatives, and a same-order Sobolev energy estimate supplies the phase flow. Comparing the full dispersive symbols, rather than the discontinuous sign multipliers separately, gives joint continuity in the frequency, including at resonances. This approach does not impose a Diophantine condition.

The results are distinct from local theories for bounded or quasi-periodic profiles. For bounded data, earlier results cover bore-like data \cite{iorio1998kdv}, data of sublinear growth \cite{fonseca2000benjamin}, and Zhidkov spaces \cite{gallo2005kdv}; J\"ockel proves local well-posedness for a class of bounded data that includes periodic and bore-like profiles \cite{jockel2024local}. For spatially quasi-periodic data, Aitzhan and Ambrose establish a local theory \cite{aitzhan2024local}, Papenburg develops a quasi-periodic local theory using a quasi-periodic gauge transform and decoupling estimates \cite{papenburg2024local,papenburg2025bo}, and Linares and Zhou treat the intermediate long wave equation with quasi-periodic data, with a Benjamin--Ono consequence \cite{linareszhou2026}. The present physical-space theorem requires no representation of the datum by a phase function. Conversely, the phase theorem gives global well-posedness and joint frequency continuity at a high Sobolev threshold, and is not a claim of optimal regularity.

There are two different recurrence questions. The spatial flow preserves the translation hull of a Bohr almost periodic datum, and hence preserves spatial almost periodicity. This does not imply recurrence of the orbit as time varies. For the periodic Benjamin--Ono equation every orbit is almost periodic in time \cite{gerard2023sharp}. In the phase setting with $\nu\ge2$, this can fail: for suitable fixed Liouville frequencies, arbitrarily small analytic phase data have positive-time orbits that are not precompact in phase $L^2$. The construction uses a Galilean shift by a phase-dependent function constant along each rational physical orbit, followed by a Baire-category argument and joint continuity in frequency. It gives an existence result at selected Liouville frequencies, not at a prescribed frequency.

\subsection{Notation and main results}

We use $\mathbb T^\nu=(\mathbb R/2\pi\mathbb Z)^\nu$ with normalized Haar measure $d\mu$. For $m\ge0$,
\[
 \|f\|_{C_b^m}=\sum_{j=0}^m\|\partial_x^jf\|_\infty.
\]
For phase functions, set
\[
 \langle n\rangle=(1+|n|^2)^{1/2},\qquad
 \|v\|_{H^s}^2=\sum_{n\in\mathbb Z^\nu}\langle n\rangle^{2s}|\widehat v(n)|^2,
 \qquad
 \|v\|_{\mathcal W^k}=\sum_{n\in\mathbb Z^\nu}\langle n\rangle^k|\widehat v(n)|.
\]
Thus $H^s(\mathbb T^\nu)\hookrightarrow\mathcal W^k$ whenever $s>k+\nu/2$. Given $\omega\in\mathbb R^\nu$, write
\[
 \partial_\omega=\omega\cdot\nabla_\theta,\qquad D_\omega=-i\partial_\omega,
 \qquad A_\omega=H_\omega\partial_\omega^2,
\]
where $D_\omega$ has symbol $\omega\cdot n$, $H_\omega$ has symbol $-i\operatorname{sgn}(\omega\cdot n)$, and $A_\omega$ has symbol $i(\omega\cdot n)|\omega\cdot n|$. We set $\operatorname{sgn}(0)=0$. The phase equation is
\begin{equation}\label{eq:phase}
 \partial_tv=A_\omega v-\partial_\omega(v^2),\qquad v(0)=v_0.
\end{equation}
The physical restriction with phase origin $\theta$ is $u(t,x)=v(t,\theta+\omega x)$.

\begin{theorem}[Global physical flow]\label{thm:physical}
For every real $f\in C_b^\infty(\mathbb R)$, equation \eqref{eq:bo} has a unique solution in $C^\infty(\mathbb R;C_b^\infty(\mathbb R))$. The maps $\Phi^t$ form a jointly continuous group commuting with translations. For every $m\ge0$ and $B<\infty$ there is $C_{m,B}$ such that
\begin{equation}\label{eq:physical-growth}
 \|\Phi^tf\|_{C_b^m}\le C_{m,B}(1+|t|)^{m+1}
 \quad\text{if }\|f\|_{C_b^{m+2}}\le B.
\end{equation}
On bounded time intervals the trajectory map is continuous into $C([-T,T];C_b^\infty)$ and maps bounded sets to bounded sets.
\end{theorem}

\begin{theorem}[Stability and spatial locality]\label{thm:locality}
For each integer $m\ge0$ and $0<\alpha<1$, there is an integer $M$ such that, if $\|f\|_{C_b^M}+\|g\|_{C_b^M}\le B$, then
\begin{equation}\label{eq:uniform-stability}
 \sup_{|t|\le T}\|\Phi^tf-\Phi^tg\|_{C_b^m}
 \le C_{m,\alpha,B,T}\|f-g\|_\infty^\alpha.
\end{equation}
For $0<\delta<3/2$, there is an integer $M$ such that, under the same type of bound, if $f=g$ on $[y-R,y+R]$, $R\ge1$, then
\[
 \sup_{|t|\le T}|\partial_x^m(\Phi^tf-\Phi^tg)(y)|
 \le C_{m,\delta,B,T}R^{-\delta}.
\]
On bounded subsets of $C_b^\infty$, the trajectory map is continuous from $C^\infty_{\rm loc}$ to $C([-T,T];C^\infty_{\rm loc})$.
\end{theorem}

\begin{corollary}[Spatial almost periodicity]\label{cor:ap}
If $f\in C_b^\infty$ is Bohr almost periodic, then $\Phi^tf$ is Bohr almost periodic for each $t$. The translation hulls are equivariantly homeomorphic, and the additive groups generated by the Bohr spectra coincide. Smooth limit-periodic data with bounded derivatives remain limit-periodic.
\end{corollary}

\begin{theorem}[Finite physical regularity]\label{thm:finite}
For real $f\in W^{6,\infty}(\mathbb R)$, using its continuous representative, equation \eqref{eq:bo} has a unique global solution in $C(\mathbb R;C_b^3)\cap C^1(\mathbb R;C_b^0)$. On bounded $W^{6,\infty}$ sets the trajectory map is continuous from the uniform norm into $C([-T,T];C_b^3)$. For $0\le m\le3$, the growth estimate in Theorem~\ref{thm:physical} holds with the initial $W^{m+2,\infty}$ norm.
\end{theorem}

\begin{theorem}[Global phase flow]\label{thm:main}
Let $\nu\ge1$ and let $s>\nu/2+10$ be an integer. For every $\omega\in\mathbb R^\nu$ and real $u_0\in H^s(\mathbb T^\nu)$, equation \eqref{eq:phase} has a unique global solution in $C(\mathbb R;H^s)\cap C^1(\mathbb R;H^{s-2})$. For every $T<\infty$, the map $(\omega,u_0)\mapsto\Phi_\omega(u_0)$ into $C([-T,T];H^s)$ is continuous and maps bounded sets to bounded sets. At fixed $\omega$ this is a group in time. For every phase origin, the physical restriction is the classical solution of Theorem~\ref{thm:finite} with the restricted initial datum.
\end{theorem}

The physical-space theorem is proved by long-circle approximation and localized periodic Lax moments. The phase theorem uses spatial locality and same-order energy estimates. We do not claim optimal regularity or locality, nor uniqueness for arbitrary bounded distributional solutions. The Lean formalization and its precise scope are described in the final section.

\subsection{Long-time behavior}

The spatial almost-periodicity statement concerns the translation orbit at a fixed time. The following result concerns instead the time orbit.
\begin{theorem}[A nonprecompact orbit at a fixed frequency]
Let $\nu\ge2$, $\rho>0$, $\varepsilon>0$, and let $\mathcal O\subset\mathbb R^\nu\setminus\{0\}$ be nonempty and open. There are $\omega\in\mathcal O$ and $f$ in the real mean-zero analytic Wiener space
\[
 \mathcal A_\rho^0=\left\{f:\sum_{n\in\mathbb Z^\nu}e^{\rho|n|}|\widehat f(n)|<\infty,\quad \widehat f(0)=0\right\}
\]
such that $0<\|f\|_{\mathcal A_\rho}<\varepsilon$, $\widehat f(e_j)\ne0$ for each coordinate vector $e_j$, and
\[
 \omega\cdot n\ne0\quad(n\ne0),\qquad
 \limsup_{|n|\to\infty}\frac{\log^+(1/|\omega\cdot n|)}{|n|}=\infty.
\]
For $v(t)=\Phi_\omega(f)(t)$ and every $N\ge1$, there is an integer $t_N>N$ such that
\[
 \|P_{>N}v(t_N)\|_2>\tfrac12\|f\|_2.
\]
Consequently, the positive-time orbit is not relatively compact in phase $L^2$, and $\limsup_{t\to\infty}\|v(t)\|_{H^r}=\infty$ for every $r>0$. Neither the phase-valued orbit nor its physical restriction $t\mapsto v(t,\omega\cdot)$ is Bohr almost periodic in time.
\end{theorem}

The theorem gives no explicit formula for the selected pair and does not assert the same conclusion at a prescribed Diophantine frequency. Its mechanism is independent of finite-time regularity: it produces a fixed analytic datum whose orbit transfers a definite amount of $L^2$ mass to arbitrarily high phase frequencies along a sequence of large times.

\section{Localized Lax moments on long circles}\label{sec:moments}
For a smooth $P$-periodic real solution $u$, set $h=2\pi/P$, write $\varphi=h x$, and let $\mathcal H=L_+^2$ be the Hardy space of the nonnegative Fourier modes. Until Section~\ref{sec:comparison}, circle norms and inner products use $dx/P$ and the subscript $2,\rm av$. Inner products are linear in the first argument. Put
\[
 T_b F=\Pi(bF),\qquad SF=e^{ihx}F,\qquad
 L_u=D_x-T_u,\quad B_u=i(T_{|D_x|u}-T_u^2),\quad f_m(t)=L_u(t)^m1.
\]
Here $\Pi$ is the orthogonal Hardy projection. Since $T_u$ is bounded self-adjoint for real $u$, $L_u$ is self-adjoint on $H^1_+$. For every integer $j\ge1$, $\Dom L_u^j=H_+^j$. In fact, $T_u$ is bounded on each $H_+^j$ by Leibniz's rule and commutation of $\Pi$ with $D_x$. If $F\in H_+^1$ and $L_uF\in H_+^k$, then $D_xF=L_uF+T_uF$ successively gives $F\in H_+^2,\ldots,H_+^{k+1}$. The converse follows directly by applying $D_x-T_u$. This also gives equivalence of the fixed-period graph and Sobolev norms by induction. No uniform graph-equivalence constant is used here.

\begin{lemma}[Transport of the Lax iterates]\label{lem:transport}
There is a unitary operator $\mathcal Q(t)$ on $\mathcal H$ such that, with
$L(0)=L_{u(0)}$,
\begin{equation}\label{eq:Q-transport}
 \mathcal Q(t)1=1,\qquad
 \mathcal Q(t)^*L_u(t)\mathcal Q(t)=L(0),\qquad
 \mathcal Q(t)^*S\mathcal Q(t)=e^{-ith^2}Se^{-2ithL(0)}.
\end{equation}
In particular, $f_m(t)=\mathcal Q(t)f_m(0)$ for every $m\ge0$. Hence
$\|f_m(t)\|_{2,\rm av}$ and $\langle f_m(t),1\rangle$ are independent of $t$.
\end{lemma}
\begin{proof}
Let $\mathcal U(t)$ be the unitary propagator of $\partial_tF=B_u(t)F$ on
$\mathcal H$, normalized by $\mathcal U(0)=I$. The Lax equation
$L_u'=[B_u,L_u]$ gives
\[
 \mathcal U(t)^*L_u(t)\mathcal U(t)=L(0).
\]
Since $\Pi|D_x|u=D_x\Pi u$ and $T_u\Pi u=\Pi(u\Pi u)$,
\[
 B_u1=i\bigl(\Pi|D_x|u-T_u\Pi u\bigr)
      =i\bigl(D_x\Pi u-\Pi(u\Pi u)\bigr)
      =-iL_u^21.
\]
Consequently,
\[
 \frac{d}{dt}\bigl(\mathcal U(t)^*1\bigr)
 =-\mathcal U(t)^*B_u(t)1
 =iL(0)^2\mathcal U(t)^*1.
\]
As $\mathcal U(0)^*1=1$, we obtain
$\mathcal U(t)^*1=e^{itL(0)^2}1$. Set
\[
 \mathcal Q(t):=\mathcal U(t)e^{itL(0)^2}.
\]
Then $\mathcal Q(t)$ is unitary, $\mathcal Q(t)1=1$, and
\[
 \mathcal Q(t)^*L_u(t)\mathcal Q(t)
 =e^{-itL(0)^2}\mathcal U(t)^*L_u(t)\mathcal U(t)e^{itL(0)^2}
 =L(0).
\]
By \cite[Lemma~1]{gerard2023explicit} at spacing $h$,
\[
 \mathcal U(t)^*S^*\mathcal U(t)
 =e^{it(L(0)+h)^2}S^*e^{-itL(0)^2}.
\]
Conjugating this identity by $e^{itL(0)^2}$ and using
$(L(0)+h)^2=L(0)^2+2hL(0)+h^2$ gives
\[
 \mathcal Q(t)^*S^*\mathcal Q(t)
 =e^{ith^2}e^{2ithL(0)}S^*.
\]
Taking adjoints yields the third identity in \eqref{eq:Q-transport}.

Finally, $\mathcal Q(t)1=1$ and
$\mathcal Q(t)^*L_u(t)\mathcal Q(t)=L(0)$ give
$L_u(t)\mathcal Q(t)=\mathcal Q(t)L(0)$. Therefore
\[
 f_m(t)=L_u(t)^m1
       =L_u(t)^m\mathcal Q(t)1
       =\mathcal Q(t)L(0)^m1
       =\mathcal Q(t)f_m(0).
\]
Since $\mathcal Q(t)$ is unitary and fixes $1$, both
$\|f_m(t)\|_{2,\rm av}$ and $\langle f_m(t),1\rangle$ are conserved.
\end{proof}

Fix $\tau\ge1$ and $|t|\le\tau$. We can repeat the physical period an integer number of times to arrange $h\tau\le1$. The Fourier symbols defining the equation agree on the original modes, so periodic uniqueness identifies the solution on the larger circle. For $x_0\in\R$ and $\rho=e^{-h\tau}$ let
\begin{equation}\label{eq:kernel}
 g=g_{x_0,\tau}=\frac{\sqrt{1-\rho^2}}{1-\rho e^{ih(x-x_0)}}.
\end{equation}
This is the normalized kernel at $\zeta=\rho e^{ihx_0}$ in the disk coordinate $e^{ihx}$. Its norm is one. For integers $k\ge0$,
\begin{equation}\label{eq:kernel-bounds}
 \|D_x^kg\|_{2,\rm av}\le C_k\tau^{-k},\qquad
 \|g\partial_x^k(g^{-1})\|_\infty\le C_k\tau^{-k}.
\end{equation}
For $k=0$ both claims are immediate. For $k\ge1$, the first squared norm is $(1-\rho^2)\sum_{n\ge1}(hn)^{2k}\rho^{2n}$; use $(h\tau n)^{2k}e^{-h\tau n}\le C_k$ and the sum of $e^{-h\tau n}$ to bound it by $C_k\tau^{-2k}$. The second quantity is at most $h^k\rho/(1-\rho)\le C h^{k-1}/\tau$. Also $1-\rho^2\ge c h\tau$ and $|1-\rho e^{ih(x-x_0)}|\le 2h\tau$ for $|x-x_0|\le\tau$. Since $P\ge2\pi\tau$, this shows
\begin{equation}\label{eq:kernel-local}
 \frac{|g(x)|^2}{P}\ge\frac{c}{\tau}\quad (|x-x_0|\le\tau),\qquad
 \int_{x_0-1}^{x_0+1}|F|^2\,dx\le C\tau\|gF\|_{2,\rm av}^2.
\end{equation}
The integral bound holds for every periodic $F$ by integrating over a representative period containing this interval.

\begin{lemma}[Uniform localized moments]\label{lem:localized-moments}
Let $M\ge1$ and $\|u(0)\|_{\Cb M}\le B$. If $|t|\le\tau$ and $h\tau\le1$, then
\begin{equation}\label{eq:localized-moments}
 \|L_u(t)^j g_{x_0,\tau}\|_{2,\rm av}\le C_{M,B}\qquad(0\le j\le M),
\end{equation}
uniformly in the period, $x_0$, and $\tau$.
\end{lemma}
\begin{proof}
Set $z=\rho e^{-ihx_0}$, $V=\mathcal Q^*S\mathcal Q$, and $\psi=\mathcal Q^*g$. Since
\[
 g=\sqrt{1-\rho^2}\,(I-zS)^{-1}1,
\]
we have
\begin{equation}\label{eq:pulled}
 (I-zV)\psi=\sqrt{1-\rho^2}\,1,
 \qquad \|\psi\|_{2,\rm av}=1.
\end{equation}
As $\|V\|_{\rm op}=1$, the inverse $(I-zV)^{-1}$ exists and
\begin{equation}\label{eq:pulled-inverse}
 \|(I-zV)^{-1}\|_{\rm op}\le(1-\rho)^{-1}\le C(h\tau)^{-1}.
\end{equation}

Next we control commutators with $D_x$. Put $E(a)=e^{iaD_x}$ and
$L_a=E(a)L(0)E(-a)=D_x-T_{u(0,\cdot+a)}$. For $1\le k\le M$, the Duhamel formula writes $\partial_a^ke^{-2ithL_a}$ as a finite sum of time-ordered integrals with $r\ge1$ factors, each of the form $\partial_x^s u(0,\cdot+a)$ with $1\le s\le k$. Each term is bounded by $C_{k,B}(h|t|)^r$, where $r\le k$. Since $\|u(0)\|_{\Cb M}\le B$ and $h|t|\le h\tau\le1$,
\[
 \|\partial_a^ke^{-2ithL_a}\|_{\rm op}
 \le C_{k,B}\sum_{r=1}^k(h|t|)^r
 \le C_{k,B}h\tau.
\]
Because $E(a)SE(-a)=e^{iha}S$, it follows that $V_a:=E(a)VE(-a)$ is $C^M$
in operator norm and
\begin{equation}\label{eq:commutator-small}
 \|\partial_a^kV_a\|_{\rm op}\le C_{k,B}h\tau
 \qquad(1\le k\le M).
\end{equation}

Applying $E(a)$ to \eqref{eq:pulled} gives
\[
 (I-zV_a)E(a)\psi=\sqrt{1-\rho^2}\,1.
\]
For $|a|$ small, $V_a$ is unitary, so the inverse on the left is bounded by
$(1-\rho)^{-1}$. By \eqref{eq:commutator-small}, the map
$a\mapsto E(a)\psi$ is $C^M$ in $L^2$ near $a=0$. It follows that
$\psi\in\Dom D_x^M$ and $\partial_a^jE(a)\psi|_{a=0}=(iD_x)^j\psi$.
Differentiating the last display $j$ times at $a=0$ and dividing by $i^j$,
we obtain, with $\operatorname{ad}_{D_x}V=[D_x,V]$,
\[
 (I-zV)D_x^j\psi
 =z\sum_{r=1}^j\binom jr
   (\operatorname{ad}_{D_x}^rV)D_x^{j-r}\psi,
 \qquad 1\le j\le M.
\]
Since $h\tau\le1$ implies $1-\rho\ge c h\tau$, the factors $h\tau$ in
\eqref{eq:pulled-inverse} and \eqref{eq:commutator-small} cancel.
Induction on $j$, starting from $\|\psi\|_{2,\rm av}=1$, gives
\[
 \|D_x^j\psi\|_{2,\rm av}\le C_{j,B}\qquad(0\le j\le M).
\]

Finally, $L(0)=D_x-T_{u(0)}$ and $\|u(0)\|_{\Cb M}\le B$ give
$\|T_{u(0)}F\|_{H^r}\le C_{r,B}\|F\|_{H^r}$ for $r\le M-1$, uniformly in
the period. Iterating $L(0)=D_x-T_{u(0)}$ therefore yields
$\|L(0)^j\psi\|_{2,\rm av}\le C_{M,B}$ for $j\le M$. Since
$L_u(t)^j\mathcal Q(t)=\mathcal Q(t)L(0)^j$ and $\mathcal Q(t)$ is unitary,
\[
 \|L_u(t)^jg_{x_0,\tau}\|_{2,\rm av}
 =\|L(0)^j\psi\|_{2,\rm av}\le C_{M,B}.
\]
This proves \eqref{eq:localized-moments}.
\end{proof}

\section{Recovery of the potential}\label{sec:recovery}
We write $\|b\|_{\uloc}=\sup_{y\in\R}(\int_{y-1}^{y+1}|b|^2\,dx)^{1/2}$.
\begin{lemma}[Toeplitz--Poisson identity]\label{lem:poisson}
For real $u$ and $g$ as in \eqref{eq:kernel}, let $a_g=\langle T_ug,g\rangle$. Then
\begin{equation}\label{eq:poisson}
 2\Re(T_ug/g)=u+a_g,\qquad \|ug\|_{2,\rm av}\le3\|T_ug\|_{2,\rm av}.
\end{equation}
\end{lemma}
\begin{proof}
Put $\zeta=\rho e^{ihx_0}$ and $u_+=\Pi u$. Then
$u=u_++\overline{u_+}-\av{u}$. Since $g$ is the Szeg\H{o} kernel at
$\zeta$,
\[
 \langle F,g\rangle=\sqrt{1-\rho^2}\,F(\zeta)
\]
for every analytic $F$ in the Hardy space. Analytic multiplication gives
$T_{u_+}g=u_+g$. Testing $T_{\overline{u_+}}g$ against analytic $h$ and
using the reproducing identity yields
\[
 \langle T_{\overline{u_+}}g,h\rangle
 =\langle g,u_+h\rangle
 =\sqrt{1-\rho^2}\,\overline{u_+(\zeta)}\,\overline{h(\zeta)}
 =\langle \overline{u_+(\zeta)}g,h\rangle,
\]
so $T_{\overline{u_+}}g=\overline{u_+(\zeta)}g$. Therefore
\begin{equation}\label{eq:poisson-quotient}
 \frac{T_ug}{g}=u_++\overline{u_+(\zeta)}-\av{u}.
\end{equation}
Since $|g|^2$ is the Poisson kernel, $\av{u_+|g|^2}=u_+(\zeta)$. Hence
\[
 a_g=\langle T_ug,g\rangle
 =\av{\Bigl(u_++\overline{u_+(\zeta)}-\av{u}\Bigr)|g|^2}
 =2\Re u_+(\zeta)-\av{u}.
\]
Taking real parts in \eqref{eq:poisson-quotient} gives the first identity
in \eqref{eq:poisson}. For the second, that identity and
$|a_g|\le\|T_ug\|_{2,\rm av}$ give
\[
 \|ug\|_{2,\rm av}
 \le2\|T_ug\|_{2,\rm av}+|a_g|\|g\|_{2,\rm av}
 \le3\|T_ug\|_{2,\rm av}.
\]
\end{proof}

\begin{lemma}[Local multiplication]\label{lem:local-mult}
For $P\ge2$, periodic $b$ and $F\in H^1(\R/P\Z)$ satisfy
\begin{equation}\label{eq:local-mult}
 \|bF\|_{2,\rm av}\le C\|b\|_{\uloc}\bigl(\|F\|_{2,\rm av}+\|F\|_{2,\rm av}^{1/2}\|D_xF\|_{2,\rm av}^{1/2}\bigr).
\end{equation}
The same inequality holds with unnormalized circle norms.
\end{lemma}
\begin{proof}
Let $I$ be an interval with $1\le|I|\le2$. Choose $x_0\in I$ with
$|F(x_0)|^2\le |I|^{-1}\int_I|F|^2$. For $x\in I$,
\[
 |F(x)|^2
 \le|F(x_0)|^2+2\int_I|F|\,|F_x|
 \le\|F\|_{L^2(I)}^2+2\|F\|_{L^2(I)}\|F_x\|_{L^2(I)}.
\]
Hence
\begin{equation}\label{eq:sobolev-interval}
 \sup_I|F|^2\le C\bigl(\|F\|_{L^2(I)}^2+\|F\|_{L^2(I)}\|F_x\|_{L^2(I)}\bigr).
\end{equation}

Put $N=\lfloor P\rfloor$ and partition a period into $N$ intervals
$I_1,\dots,I_N$ of length $N^{-1}P$. Since $P\ge2$, we have
$1\le|I_\nu|\le2$. On each $I_\nu$,
\[
 \int_{I_\nu}|b|^2\le\|b\|_{\uloc}^2,
 \qquad
 \sup_{I_\nu}|F|^2
 \le C\bigl(\|F\|_{L^2(I_\nu)}^2
             +\|F\|_{L^2(I_\nu)}\|F_x\|_{L^2(I_\nu)}\bigr).
\]
Summing and using Cauchy--Schwarz gives
\[
 \sum_{\nu=1}^N\sup_{I_\nu}|F|^2
 \le C\bigl(P\|F\|_{2,\rm av}^2
           +P\|F\|_{2,\rm av}\|D_xF\|_{2,\rm av}\bigr).
\]
Therefore
\[
 \|bF\|_{2,\rm av}^2
 =\frac1P\sum_{\nu=1}^N\int_{I_\nu}|bF|^2
 \le\frac{\|b\|_{\uloc}^2}{P}\sum_{\nu=1}^N\sup_{I_\nu}|F|^2
 \le C\|b\|_{\uloc}^2
   \bigl(\|F\|_{2,\rm av}^2+\|F\|_{2,\rm av}\|D_xF\|_{2,\rm av}\bigr).
\]
Taking square roots gives \eqref{eq:local-mult}. Every term in the last
display gains the same factor $P$ when normalized norms are replaced by
unnormalized ones, so the inequality also holds for unnormalized circle
norms.
\end{proof}

\begin{proposition}[Uniform periodic bounds]\label{prop:periodic}
For the smooth periodic BO solution with $\|u(0)\|_{\Cb{m+2}}\le B$,
\begin{equation}\label{eq:periodic-growth}
 \|u(t)\|_{\Cb m}\le C_{m,B}(1+|t|)^{m+1}.
\end{equation}
The constant is independent of the period.
\end{proposition}
\begin{proof}
Put $M=m+2$ and $\tau=1+|t|$, and repeat the period so that $h\tau\le1$.
In this proof, $C$ denotes constants depending only on $m$ and $B$.

\emph{Step 1: Rough bounds.}
By $T_ug=D_xg-L_ug$, \eqref{eq:kernel-bounds} and
\eqref{eq:localized-moments},
\[
 \|T_ug\|_{2,\rm av}\le C.
\]
Applying \eqref{eq:poisson} and \eqref{eq:kernel-local} at every center
gives
\[
 \|u\|_{\uloc}\le C\tau^{1/2}.
\]
Hence, for $F\in H^1_+$, Lemma~\ref{lem:local-mult} with $b=u$ yields
\[
 \|uF\|_{2,\rm av}
 \le C\tau^{1/2}\bigl(\|F\|_{2,\rm av}
   +\|F\|_{2,\rm av}^{1/2}\|D_xF\|_{2,\rm av}^{1/2}\bigr).
\]
Since $D_xF=L_uF+T_uF$ and $\|T_uF\|_{2,\rm av}\le\|uF\|_{2,\rm av}$,
absorbing half of the derivative norm by Young's inequality gives
\begin{equation}\label{eq:graph}
 \|D_xF\|_{2,\rm av}\le2\|L_uF\|_{2,\rm av}+C\tau\|F\|_{2,\rm av}.
\end{equation}

\emph{Step 2: Base case.}
We prove the following bounds in the stated index ranges:
\begin{align}
 \|D_x^kL_u^jg\|_{2,\rm av}&\le C\tau^k &&(k+j\le M),\label{eq:mixed}\\
 \|\partial_x^ku\|_{\uloc}&\le C\tau^{k+1/2} &&(0\le k\le M-1),\label{eq:uloc}\\
 \|\partial_x^{k-1}u\|_\infty&\le C\tau^{k} &&(1\le k\le M-1).\label{eq:pointwise}
\end{align}
The bounds \eqref{eq:mixed} and \eqref{eq:uloc} at $k=0$ are
\eqref{eq:localized-moments} and Step 1. Moreover, \eqref{eq:graph} with
$F=L_u^jg$ gives \eqref{eq:mixed} at $k=1$ whenever $j+1\le M$.

For every integer $p\ge1$, differentiating
\eqref{eq:poisson-quotient} and using \eqref{eq:kernel-bounds} gives
\begin{equation}\label{eq:diff-poisson}
 \|g\partial_x^pu\|_{2,\rm av}
 \le C_p\sum_{r=0}^p\tau^{-r}
   \|D_x^{p-r}(D_xg-L_ug)\|_{2,\rm av}.
\end{equation}
Indeed, $a_g$ is constant in $x$, and Leibniz applied to
$g\partial_x^p(T_ug/g)$ leaves $D_x^pT_ug$ together with the terms
$D_x^rT_ug\cdot g\partial_x^{p-r}(g^{-1})$ for $r<p$; now use
$T_ug=D_xg-L_ug$. At $p=1$, \eqref{eq:diff-poisson} is $O(\tau)$ by
\eqref{eq:kernel-bounds} and \eqref{eq:mixed} at $k=1$. Hence
\eqref{eq:kernel-local} gives \eqref{eq:uloc} at $k=1$, and
\eqref{eq:sobolev-interval} with $F=u$ gives \eqref{eq:pointwise} at
$k=1$.

\emph{Step 3: Induction.}
Assume the three bounds hold through $k$, where $1\le k\le M-1$, and let
$F=L_u^jg$ with $j+k+1\le M$. Leibniz and the commutation of $D_x$ with
$\Pi$ give
\[
 D_x^{k+1}F
 =D_x^kL_uF
  +\sum_{\ell=0}^k\binom{k}{\ell}
    \Pi\bigl((D_x^\ell u)D_x^{k-\ell}F\bigr).
\]
The first term is $O(\tau^k)$ by \eqref{eq:mixed} applied to
$L_uF=L_u^{j+1}g$. For $\ell<k$, \eqref{eq:pointwise} at $\ell+1$ and
\eqref{eq:mixed} at $k-\ell$ bound the $\ell$th summand by
$C\tau^{\ell+1}\tau^{k-\ell}=C\tau^{k+1}$. For $\ell=k$, we have
$\|F\|_{2,\rm av}\le C$ by \eqref{eq:mixed} and
$\|D_xF\|_{2,\rm av}\le C\tau$ by \eqref{eq:graph}; therefore
Lemma~\ref{lem:local-mult} with $b=D_x^ku$ and \eqref{eq:uloc} at $k$
give
\[
 \|\Pi((D_x^ku)F)\|_{2,\rm av}\le C\tau^{k+1}.
\]
Thus \eqref{eq:mixed} holds at $k+1$.

If $k+1\le M-1$, then \eqref{eq:diff-poisson} at $p=k+1$ is
$O(\tau^{k+1})$ by \eqref{eq:kernel-bounds} and \eqref{eq:mixed} with
$j=1$. Hence \eqref{eq:kernel-local} gives \eqref{eq:uloc} at $k+1$.
Applying \eqref{eq:sobolev-interval} to $\partial_x^ku$, with
\eqref{eq:uloc} at $k$ and $k+1$, then bounds
$\|\partial_x^ku\|_\infty^2$ by
$C(\tau^{2k+1}+\tau^{2k+2})\le C\tau^{2k+2}$, proving
\eqref{eq:pointwise} at $k+1$.

The induction yields \eqref{eq:mixed} through order $M$ and
\eqref{eq:pointwise} through index $M-1=m+1$. Taking $k=m+1$ in
\eqref{eq:pointwise}, together with the lower-order bounds, gives
\eqref{eq:periodic-growth}.
\end{proof}

\section{Spatial comparison}\label{sec:comparison}
All line norms in this section are unnormalized. Fix an even $\eta\in C_c^\infty(\R)$ with $\eta=1$ near $0$, put
\[
 K_0=\mathrm{p.v.}\,\frac{\eta(x)}{\pi x},\qquad K_\infty=\frac{1-\eta(x)}{\pi x},
\]
and for $w\in\Cb3$ define
\begin{equation}\label{eq:generator}
 Aw=K_0*w_{xx}+K_\infty''*w,
\end{equation}
with the first convolution read as $K_0*(w_{xx}(\cdot)-w_{xx}(x))$; the difference is integrable by oddness of $K_0$ and $\|w_{xxx}\|_\infty<\infty$, while $K_\infty''\in L^1$. On Schwartz functions and on Fourier modes, integration by parts gives $A=H\partial_x^2$; replacing $\eta$ by $\eta'$ changes \eqref{eq:generator} by
\[
 f*w_{xx}-f''*w=0,\qquad f=\frac{\eta-\eta'}{x}\in C_c^\infty(\R).
\]
Duality agrees with the distributional operator in this class, and the transposed operator is $-A$:
\[
 \langle Aw,\varphi\rangle=-\langle w,A\varphi\rangle\qquad(w\in\Cb3,\ \varphi\in\mathcal S),
\]
for the near term by the subtracted integral and Fubini, for the far term by $K_\infty''\in L^1$. Consequently
\begin{equation}\label{eq:A-bound}
 \|Aw\|_{\Cb m}\le C_m\|w\|_{\Cb{m+3}},
\end{equation}
and
\[
 w_j\to w\ \text{in }C^{m+2}_{\rm loc},\quad \sup_j\|w_j\|_{\Cb{m+3}}\le M
 \quad\Longrightarrow\quad Aw_j\to Aw\ \text{in }C^m_{\rm loc}.
\]
Indeed, for $a,b>0$ and $x$ in a fixed compact set,
\[
 |Aw_j(x)-Aw(x)|
 \le CaM+M\int_{|z|\ge b}|K_\infty''(z)|\,dz+o(1)\qquad(j\to\infty),
\]
where the first term bounds the near part with $|x-y|\le a$, the second the far part with $|x-y|\ge b$, and the remainder uses local convergence. The argument is uniform on time strips.

Fix $\chi\in C_c^\infty((-1,1))$, $0\le\chi\le1$, equal to one on $[-1/2,1/2]$, and write $\chi_R(x)=\chi(x/R)$ for $R\ge1$.
\begin{lemma}[Cutoff commutators]\label{lem:cutoff}
For $w\in\Cb 3$ and $W\in H^2(\R)$ respectively,
\begin{equation}\label{eq:comm-cut}
 \|[\chi_R,A]w\|_2\le CR^{-1/2}\|w\|_{\Cb 2},\qquad
 \|[\chi_R,A]W\|_2\le CR^{-1}\|W\|_{H^2}.
\end{equation}
\end{lemma}
\begin{proof}
From \eqref{eq:generator},
\[
 [\chi_R,A]w=[\chi_R,K_0*]w_{xx}-K_0*(2\chi_R'w_x+\chi_R''w)+[\chi_R,K_\infty'']w,
\]
where each convolution commutator inserts $\chi_R(x)-\chi_R(x-y)$ into the kernel. By the fundamental theorem of calculus,
\[
 \|\chi_R(\cdot)-\chi_R(\cdot-y)\|_2\le |y|\|\chi_R'\|_2\le C|y|R^{-1/2},\qquad
 \|\chi_R(\cdot)-\chi_R(\cdot-y)\|_\infty\le C|y|R^{-1}.
\]
The kernel $K_0*$ is $L^2$-bounded, and $yK_0(y)$, $yK_\infty''(y)$ are integrable; also $\|\chi_R'\|_2\le CR^{-1/2}$, $\|\chi_R''\|_2\le CR^{-3/2}$. Minkowski therefore gives
\[
 \|[\chi_R,A]w\|_2\le CR^{-1/2}\|w\|_{\Cb2},
\]
and using the $L^\infty$ bound on the difference together with the $L^2$ bounds on $W,W_{xx}$,
\[
 \|[\chi_R,A]W\|_2\le CR^{-1}\|W\|_{H^2},
\]
first for smooth $W$ and then by density.
\end{proof}

For bounded classical solutions $u,v$ put $w=u-v$, $a=u+v$ and $z=\chi_Rw$. Then
\[
 w_t=Aw-\partial_x(aw),\qquad
 z_t=Az-\partial_x(az)+a\chi_R'w+[\chi_R,A]w .
\]
For solutions in the class of \autoref{thm:finite} one has $z\in H^2$, $z_t\in L^2$, and skew-adjointness together with integration by parts gives
\[
 \tfrac12\tfrac{d}{dt}\|z\|_2^2=-\tfrac12\int a_xz^2\,dx+\langle a\chi_R'w+[\chi_R,A]w,z\rangle .
\]
Applying the resulting absolute derivative inequality to $(\|z\|_2^2+\varepsilon^2)^{1/2}$, using Gronwall in either time direction and letting $\varepsilon\downarrow0$,
\begin{equation}\label{eq:cutoff-energy}
 \sup_{|t|\le T}\|z(t)\|_2\le C\Bigl(\|z(0)\|_2+\int_{-T}^T(\|a\chi_R'w\|_2+\|[\chi_R,A]w\|_2)\,dt\Bigr),
\end{equation}
with $C$ depending only on $T$ and $\|a_x\|_\infty$. Under uniform $\Cb2$ bounds the error terms are $O(R^{-1/2})$. The same estimate applies to translated cutoffs and to solutions with different periods.

For integers $0\le m<K$ we use
\begin{equation}\label{eq:local-interpolation}
 \|w\|_{C^m([-1,1])}\le C_{m,K}\bigl(\|w\|_{L^2([-2,2])}^{\vartheta}\|w\|_{C^K([-2,2])}^{1-\vartheta}+\|w\|_{L^2([-2,2])}\bigr),\quad
 \vartheta=\frac{K-m}{K+1/2}.
\end{equation}
To prove it, extend a cutoff of $w$ supported in $(-2,2)$ by zero and convolve at scale $\varepsilon\in(0,1]$ with a smooth compactly supported kernel $\kappa_\varepsilon$ of integral one and vanishing moments $1,\ldots,K-1$; such a kernel is a finite linear combination of dilates of a fixed smooth normalized kernel, solving the Vandermonde system for its moments. Cauchy--Schwarz and Taylor's formula give
\[
 \|\partial^m(\kappa_\varepsilon*w)\|_\infty\le C\varepsilon^{-m-1/2}\|w\|_{L^2([-2,2])},\qquad
 \|\kappa_\varepsilon*w-w\|_{C^m}\le C\varepsilon^{K-m}\|w\|_{C^K([-2,2])},
\]
and minimizing over $\varepsilon\le1$ yields \eqref{eq:local-interpolation}, including the linear term when the balancing scale exceeds one. With $L^\infty$ in place of $L^2$ in the smoothed term the same argument gives the global bound
\[
 \|w\|_{\Cb m}\le C\big(\|w\|_\infty^{1-m/K}\|w\|_{\Cb K}^{m/K}+\|w\|_\infty\big).
\]

\begin{proposition}[Two-stage spatial comparison]\label{prop:two-stage}
Let $K\ge3$ and suppose the two classical solutions have uniform $\Cb K$ bounds on $[-T,T]$ and agree initially on $[-R,R]$. Then
\begin{align}
 \sup_{|t|\le T}\|w(t)\|_{L^2([-R/2,R/2])}&\le CR^{-1/2},\label{eq:inner1}\\
 \sup_{|t|\le T}\|w(t)\|_{L^2([-R/16,R/16])}&\le CR^{-3/2+2/K}.\label{eq:inner2}
\end{align}
Consequently for $0\le m<K$,
\begin{equation}\label{eq:comparison-exponent}
 \sup_{|t|\le T}\|w(t)\|_{C^m([-1,1])}\le CR^{-\delta_{m,K}},\qquad
 \delta_{m,K}=\left(\frac32-\frac2K\right)\frac{K-m}{K+1/2}.
\end{equation}
Constants are independent of $R\ge1$ and the periods, if any.
\end{proposition}
\begin{proof}
Since $\chi_Rw(0)=0$, \eqref{eq:cutoff-energy} and \eqref{eq:comm-cut} give \eqref{eq:inner1}.

For \eqref{eq:inner2} let $R$ be large, let $\eta_R$ be a rescaled cutoff supported in $(-R/2,R/2)$ and equal to one on $[-R/4,R/4]$, and put
\[
 w_1=\eta_Rw,\qquad w_2=(1-\eta_R)w.
\]
By \eqref{eq:inner1}, Leibniz and the support size,
\[
 \|w_1\|_2\le CR^{-1/2},\qquad \|w_1\|_{H^K}\le CR^{1/2},\qquad
 \|w_1\|_{H^2}\le\|w_1\|_2^{1-2/K}\|w_1\|_{H^K}^{2/K}\le CR^{-1/2+2/K},
\]
the last by H\"older in the Fourier integral defining the Sobolev norm. Hence \eqref{eq:comm-cut} gives
\[
 \|[\chi_{R/8},A]w_1\|_2\le CR^{-3/2+2/K}.
\]
For $x\in\supp\chi_{R/8}$ the function $w_2$ vanishes on $|x-y|<R/8$; for large $R$ the near kernel does not contribute and $K_\infty''(x-y)=2/(\pi(x-y)^3)$. Thus
\[
 |Aw_2(x)|\le C\|w\|_\infty\int_{|z|\ge R/8}|z|^{-3}\,dz\le CR^{-2},
 \qquad \|\chi_{R/8}Aw_2\|_2\le CR^{-3/2},
\]
and, since $\chi'_{R/8}$ is supported where $w=w_1$,
\[
 \|a\chi'_{R/8}w\|_2\le C\|a\|_\infty R^{-1}\|w_1\|_2\le CR^{-3/2}.
\]
\eqref{eq:cutoff-energy} with the smaller cutoff and zero initial term gives \eqref{eq:inner2}.

For $R\ge32$ the controlled interval contains $[-2,2]$, so \eqref{eq:local-interpolation} proves \eqref{eq:comparison-exponent}. For bounded $R$ enlarge the constants using the assumed uniform bound.
\end{proof}

For each fixed $m$, $\delta_{m,K}\to3/2$ as $K\to\infty$. For the phase argument we will use $\delta_{0,8}=20/17$. The fact that this exceeds one, not merely that it is positive, is what is needed there.

\section{The physical flow}\label{sec:physical}
\begin{proof}[Proof of \autoref{thm:physical}]
Fix $\beta\in C_c^\infty((-2,2))$ with $\beta=1$ on $[-1,1]$, put $f_R(x)=\beta(x/R)f(x)$ and extend $f_R$ $8R$-periodically. Then
\begin{equation}\label{eq:physical-data}
 \|f_R\|_{C_b^j}\le C_j\|f\|_{C_b^j}\qquad(j\ge0,\ R\ge1).
\end{equation}
Let $u_R$ be the periodic solution. By \autoref{prop:periodic} and \eqref{eq:physical-data}, for every $k$,
\begin{equation}\label{eq:physical-periodic}
 \|u_R(t)\|_{C_b^k}\le C_{k,B}(1+|t|)^{k+1},\qquad B=\|f\|_{C_b^{k+2}}.
\end{equation}

Fix $m$ and $K>m$ with $K\ge3$. On a compact interval $J$, for $R\ge 2\max_{y\in J}|y|+2$ every $y\in J$ satisfies $[y-R/2,y+R/2]\subset[-R,R]$, where $f_{2R}=f_R$. Hence \autoref{prop:two-stage} with center $y$ and radius $R/2$, together with \eqref{eq:physical-periodic} at order $K$, gives
\begin{equation}\label{eq:physical-dyadic}
 \sup_{|t|\le T}\|\partial_x^m(u_{2R}-u_R)(t)\|_{C(J)}
 \le C_{m,K,B,T}\,R^{-\delta_{m,K}}.
\end{equation}
Since $\delta_{m,K}>0$, the sequence $(u_{2^l})_l$ is Cauchy in $C([-T,T];C^m_{\rm loc})$ for every $m,T$; let $u$ be its limit. Passing to the limit pointwise in \eqref{eq:physical-periodic},
\[
 \|\partial_x^j u(t)\|_\infty\le\limsup_{l\to\infty}\|\partial_x^j u_{2^l}(t)\|_\infty\le C_{j,B}(1+|t|)^{j+1},
\]
which is \eqref{eq:physical-growth} for $j\le m$.

Put $G_R=Au_R-\partial_x(u_R^2)$ and $G=Au-\partial_x(u^2)$. On the periodic circle, $u_R(t)=f_R+\int_0^tG_R(s)\,ds$; by \eqref{eq:A-bound}, \eqref{eq:physical-periodic} and the product rule, $\sup_{|t|\le T}\|G_R(t)\|_{C_b^m}\le C_{m,T}$, and by the local continuity of \eqref{eq:generator} and \eqref{eq:physical-dyadic}, $G_R\to G$ in $C([-T,T];C^m_{\rm loc})$. Passing to the limit gives
\begin{equation}\label{eq:physical-mild}
 u(t)=f+\int_0^tG(s)\,ds
\end{equation}
in $C^m_{\rm loc}$ for every $m$ and $t$. By \eqref{eq:A-bound} and \eqref{eq:physical-growth},
\[
 \sup_{|s|\le T}\|G(s)\|_{C_b^m}\le C_{m,T}\qquad(m\ge0),
\]
so \eqref{eq:physical-mild} yields
\[
 \|u(t)-u(t')\|_{C_b^m}\le C_{m,T}|t-t'|,\qquad
 \Big\|\frac{u(t+h)-u(t)}{h}-G(t)\Big\|_{C_b^m}
 \le\sup_{|s-t|\le|h|}\|G(s)-G(t)\|_{C_b^m}\xrightarrow[h\to0]{}0.
\]
Hence $u_t=G$ in the Fr\'echet topology. Since $u(t)\mapsto G(t)$ is a smooth map $C_b^{m+3}\to C_b^m$, induction on \eqref{eq:physical-mild} gives $u\in C^k(\R;C_b^m)$ for all $k,m$, i.e.\ $u\in C^\infty(\R;C_b^\infty)$.

Let $v$ be a second solution with $v(0)=f$ and the same bounds, $w=u-v$, $a=u+v$. \eqref{eq:cutoff-energy} with zero initial value, together with \eqref{eq:comm-cut}, gives
\[
 \sup_{|t|\le T}\|w(t)\|_{L^2(-R/2,R/2)}
 \le\sup_{|t|\le T}\|\chi_Rw(t)\|_2
 \le C_T R^{-1/2}\|w\|_{C^2([-T,T]\times\R)}.
\]
Letting $R\to\infty$ gives $w=0$. This is uniqueness in the class of \autoref{thm:finite} as well, since the same estimates hold for $u,v\in C(\R;C_b^3)\cap C^1(\R;C_b^0)$. By uniqueness, both sides of each identity below solve \eqref{eq:bo} with the same initial datum:
\[
 \Phi^0=\mathrm{id},\qquad \Phi^{t+s}=\Phi^t\circ\Phi^s,\qquad \Phi^t\circ T_y=T_y\circ\Phi^t .
\]
Continuity follows from the proof of \autoref{thm:locality}, and the bounded-set statement from \eqref{eq:physical-growth}.
\end{proof}

\begin{proof}[Proof of \autoref{thm:locality}]
\emph{Locality.} Let $f=g$ on $[y-R,y+R]$, $R\ge1$, and $\|f\|_{C_b^{K+2}}+\|g\|_{C_b^{K+2}}\le B$. By \eqref{eq:physical-growth},
\[
 \sup_{|t|\le T}\big(\|u(t)\|_{C_b^K}+\|v(t)\|_{C_b^K}\big)\le C_{K,B,T}=:M_K .
\]
Shift the center in \autoref{prop:two-stage} to $y$ and use $R\ge1$:
\[
 \sup_{|t|\le T}|\partial_x^m(u-v)(t,y)|
 \le C_{m,K}M_K R^{-\delta_{m,K}},\qquad
 \delta_{m,K}=\Bigl(\frac32-\frac{2}{K}\Bigr)\frac{K-m}{K+1/2}.
\]
Since $\delta_{m,K}\to3/2$ as $K\to\infty$, for $0<\delta<3/2$ we take $K=K(m,\delta)$ with $\delta_{m,K}\ge\delta$ and $M=K+2$.

\emph{Uniform stability.} Let $K>\max\{m,2\}$ and
\[
 d=\|f-g\|_\infty,\qquad
 \Delta=\sup_{|t|\le T}\|w(t)\|_\infty,\qquad
 \beta_*=1-\frac2K,\qquad \vartheta_*=\frac{K}{K+1/2}.
\]
The case $d=0$ is uniqueness. For $d>0$ one has $\Delta\ge d$, and \eqref{eq:physical-growth} bounds $\Delta$. Global interpolation with $m=2$ gives $\sup_{|t|\le T}\|w(t)\|_{C_b^2}\le C\Delta^{\beta_*}$; inserting this in both error terms of \eqref{eq:cutoff-energy},
\begin{equation}\label{eq:stability-localized}
 \sup_{|t|\le T}\|\chi_R(\cdot-y)w(t)\|_2
 \le C\big(R^{1/2}d+R^{-1/2}\Delta^{\beta_*}\big),
 \qquad y\in\R,\ R\ge1 .
\end{equation}
For $0<d\le d_0(m,K,B,T)$ take $R=\Delta^{\beta_*}/d\ge4$; then
\[
 R^{1/2}d=R^{-1/2}\Delta^{\beta_*}=d^{1/2}\Delta^{\beta_*/2},
\qquad
 \|w(t)\|_{L^2(y-2,y+2)}\le C d^{1/2}\Delta^{\beta_*/2}.
\]
In \eqref{eq:local-interpolation} with $m=0$ the linear term is absorbed for small $d$, using the uniform bound on $\Delta$. Taking the supremum over $y$ and $t$,
\[
 \Delta\le C d^{\vartheta_*/2}\Delta^{\beta_*\vartheta_*/2}
 \quad\Longrightarrow\quad
 \Delta\le C d^{\vartheta_*/(2-\beta_*\vartheta_*)}.
\]
Global interpolation to order $m$ with the uniform $\Cb K$ bound gives
\[
 \sup_{|t|\le T}\|w(t)\|_{C_b^m}
 \le C\Delta^{1-m/K}
 \le C d^{\gamma_{m,K}},\qquad
 \gamma_{m,K}=\Bigl(1-\frac mK\Bigr)
 \frac{\vartheta_*}{2-\beta_*\vartheta_*}\xrightarrow[K\to\infty]{}1 .
\]
Choosing $K$ with $\gamma_{m,K}\ge\alpha$ proves \eqref{eq:uniform-stability} for small $d$; the uniform bound covers the remaining $d$.

\emph{Joint continuity.} Let $f_l\to f$ in $C_b^\infty$ with $\sup_l\|f_l\|_{C_b^K}<\infty$ for every $K$. By \eqref{eq:cutoff-energy} and the bounds uniform in $l$,
\[
 \sup_{|t|\le T}\|\chi_R(\cdot-y)(\Phi^tf_l-\Phi^tf)\|_2
 \le C_T\big(R^{1/2}\|f_l-f\|_\infty+R^{-1/2}\big).
\]
Hence $\limsup_l\sup_{|t|\le T}\|\Phi^tf_l-\Phi^tf\|_{L^2(y-2,y+2)}\le C_TR^{-1/2}\to0$. Local interpolation with the uniform higher bounds gives
\[
 \limsup_{l\to\infty}\sup_{|t|\le T}\|\Phi^tf_l-\Phi^tf\|_{C^m(y-2,y+2)}=0 ;
\]
covering a compact interval by finitely many centers yields convergence in $C([-T,T];C^m_{\rm loc})$ for all $m$. A convergent sequence is bounded in every seminorm, so \eqref{eq:uniform-stability} upgrades this to $\Phi^tf_l\to\Phi^tf$ in $C([-T,T];C_b^m)$ for all $m$. Together with time continuity in each seminorm this is joint continuity of $(t,f)\mapsto\Phi^tf$.
\end{proof}

\begin{proof}[Proof of \autoref{thm:finite}]
Let $\varphi_{\varepsilon_j}$ be mollifiers with $\varepsilon_j\downarrow0$, and put $f_j=\varphi_{\varepsilon_j}*f$. Then $f_j\to f$ uniformly and
\[
 \|f_j\|_{C_b^k}\le\|f\|_{W^{k,\infty}}\qquad(k\le6,\ j\ge1).
\]
Let $u_j=\Phi^tf_j$ be the smooth solutions. By \eqref{eq:physical-growth} at order $4$,
\[
 \sup_{|t|\le T}\|u_j(t)\|_{C_b^4}\le C_T\qquad(j\ge1).
\]
Set $d_{jk}=\|f_j-f_k\|_\infty\le1/4$ and $R=d_{jk}^{-1}$. By \eqref{eq:cutoff-energy} and \eqref{eq:comm-cut},
\[
 \sup_{|t|\le T}\|\chi_R(\cdot-y)(u_j-u_k)\|_2
 \le C\big(R^{1/2}d_{jk}+R^{-1/2}\big)=2C d_{jk}^{1/2},
\]
so $\|u_j(t)-u_k(t)\|_{L^2(y-2,y+2)}\le 2Cd_{jk}^{1/2}$. \eqref{eq:local-interpolation} with $K=4$, $m=3$, $\vartheta=2/9$ and the uniform $C_b^4$ bound give $d_{jk}^{1/2\cdot2/9}=d_{jk}^{1/9}$; covering by finitely many centers,
\[
 \sup_{|t|\le T}\|u_j-u_k\|_{C_b^3}\le C_T d_{jk}^{1/9}.
\]
Hence $(u_j)$ is Cauchy in $C([-T,T];C_b^3)$ and converges to $u\in C(\R;C_b^3)$. By \eqref{eq:A-bound} and the convergence of products, the integrated equation passes to the limit, $u_t=Au-\partial_x(u^2)$ in $C_b^0$, so $u\in C^1(\R;C_b^0)$. The zero-initial argument above applies in this class and yields uniqueness, and the bounds on $\|f_j\|_{C_b^k}$ give the growth estimates at orders $m\le3$. The same estimate applied to mollifications $f_j,g_k$ of two data in a fixed $W^{6,\infty}$ ball gives the asserted continuity, with exponent $1/9$.
\end{proof}

\section{Spatial almost periodicity}\label{sec:ap}
\begin{proof}[Proof of \autoref{cor:ap}]
Put $T_yf(x)=f(x+y)$ and $X_f=\overline{\{T_yf:y\in\R\}}^{\|\cdot\|_\infty}$. For $K>m\ge0$, the global interpolation inequality applied to $T_yf-T_zf$ gives
\begin{equation}\label{eq:hull-topology}
 \|T_yf-T_zf\|_{C_b^m}\le C_{m,K}\bigl(1+\|f\|_{C_b^K}^{m/K}\bigr)
 \Bigl(\|T_yf-T_zf\|_\infty^{1-m/K}+\|T_yf-T_zf\|_\infty\Bigr).
\end{equation}
Hence a uniformly Cauchy family of translates is Cauchy in every $C_b^m$, so the uniform and Fr\'echet topologies coincide on $X_f$; since $X_f$ is compact in $\|\cdot\|_\infty$, its limits lie in $C_b^\infty$ and it is compact in each $C_b^m$.

By translation covariance and continuity of $\Phi^t$,
\[
 \Phi^t(X_f)=\overline{\Phi^t\{T_yf:y\in\R\}}
 =\overline{\{T_y\Phi^tf:y\in\R\}}=X_{\Phi^tf},
\]
and
\[
 \Phi^{-t}\circ\Phi^t=\mathrm{id}_{X_f},\qquad
 \Phi^t\circ\Phi^{-t}=\mathrm{id}_{X_{\Phi^tf}},\qquad
 \Phi^tT_y=T_y\Phi^t .
\]
Thus the hulls are equivariantly homeomorphic, and compactness of $X_{\Phi^tf}$ is exactly almost periodicity of $\Phi^tf$.

For the frequency module set $d(y,z)=\|T_yf-T_zf\|_\infty$. Then $y\mapsto T_yf$ identifies $\R/\ker d$ with a dense subgroup of $X_f$, and $X_f$ is the compact abelian group completion $G_f$. A character of $G_f$ restricts on the dense translation subgroup to
\[
 \chi(y)=e^{i\lambda y},\qquad \lambda\in\R;
\]
conversely, a nonzero continuous eigenfunction $w$ of the translation action, normalized by $w(0)=1$, satisfies $w(y+z)=w(y)w(z)$ by density and is therefore a character. For the evaluation function $F(g)=g(0)$,
\[
 \widehat F(\chi_\lambda)
 =\int_{X_f}F\,\overline{\chi_\lambda}
 =\lim_{T\to\infty}\frac1{2T}\int_{-T}^TF(T_yf)e^{-i\lambda y}\,dy
 =\lim_{T\to\infty}\frac1{2T}\int_{-T}^Tf(x+y)e^{-i\lambda y}\,dy
 =\widehat f(\lambda),
\]
which is first checked on characters, where the average is $\frac1{2T}\int_{-T}^Te^{i(\lambda'-\lambda)y}\,dy$, and then extended by uniform approximation by character polynomials. Thus the characters occurring in $F$ are exactly those with $\widehat f(\lambda)\ne0$. If $\gamma\in G_f$ satisfies $\chi_\lambda(\gamma)=1$ for all of them, then uniqueness of Fourier coefficients gives $T_\gamma^*F=F$, and evaluations separate points of the hull, so $\gamma=0$. By the double annihilator theorem for compact abelian groups, the characters occurring in $F$ generate the full dual $\widehat{G_f}$. Hence the continuous eigenfrequencies are exactly the additive group generated by the Bohr spectrum, a group invariant under equivariant homeomorphism.

If $f$ is smooth and limit-periodic, choose $\varepsilon_j\downarrow0$, mollifiers $\varphi_{\varepsilon_j}$ and periodic $p_j$ with
\[
 \|\varphi_{\varepsilon_j}*(f-p_j)\|_{C_b^j}\le\frac1j .
\]
Then $\varphi_{\varepsilon_j}*p_j\to f$ in $C_b^\infty$, since for $k\le j$
\[
 \|\varphi_{\varepsilon_j}*p_j-f\|_{C_b^k}
 \le\|\varphi_{\varepsilon_j}*(f-p_j)\|_{C_b^k}
 +\|\varphi_{\varepsilon_j}*f-f\|_{C_b^k}
 \le\frac1j+\|\varphi_{\varepsilon_j}*f-f\|_{C_b^k}\xrightarrow[j\to\infty]{}0 .
\]
For each $j$, translation covariance and uniqueness make $\Phi^t(\varphi_{\varepsilon_j}*p_j)$ periodic, and continuity of the trajectory map yields
\[
 \Phi^t(\varphi_{\varepsilon_j}*p_j)\longrightarrow\Phi^tf
 \qquad\text{in }C([-T,T];C_b^\infty).
\]
Thus $\Phi^tf$ is limit-periodic.
\end{proof}

\section{The global phase flow}\label{sec:phase}
\subsection{Rational phase families}
Write nonzero rational frequencies as $\omega_j=h_jk_j$, $h_j>0$, $k_j\in\Z^\nu$ primitive, and $q_{j,n}=\omega_j\cdot n$. The notation $u_j(t,\theta)$ refers to the phase solution in this rational family; write $U_j(t,\theta,x)$ for its physical restrictions. For later use,
\[
 \widehat{\Pi_j v}(n)=\mathbf1_{\{q_{j,n}\ge0\}}\widehat v(n),\quad
 \widehat{P_{0,j}v}(n)=\mathbf1_{\{q_{j,n}=0\}}\widehat v(n),\quad
 L_j(t)=D_{\omega_j}-\Pi_j(u_j(t)\,\cdot),\quad f_{j,m}(t)=L_j(t)^m1.
\]
On each orbit $D_{\omega_j}$ and $\Pi_j$ restrict to $h_jD_\varphi$ and $\Pi$. These definitions do not depend on a repeated period.

For $\omega_j=0$ the phase flow is stationary. For nonzero rational $\omega_j$, the smooth periodic solution with initial datum $u_0(\theta+\omega_j x)$ exists for each $\theta$. Define $u_j(t,\theta)=U_j(t,\theta,0)$. Translation covariance and uniqueness give $U_j(t,\theta,x)=u_j(t,\theta+\omega_j x)$. The symbols on phase Fourier modes show that $u_j$ solves \eqref{eq:phase} once smoothness of this family is known.

We record the parameter argument, since its estimates will be used independently of the period. On a fixed circle use the unnormalized norm $\|F\|_{H^k}^2=\sum_{l=0}^k\|\partial_x^lF\|_2^2$. For
\[
 F_t=AF-2\partial_x(aF)+G
\]
differentiation gives
\begin{equation}\label{eq:linear-energy}
 \left|\frac{d}{dt}\|F\|_{H^k}\right|\le C_k\|a\|_{\Cb{k+1}}\|F\|_{H^k}+\|G\|_{H^k}
\end{equation}
in the integrated norm sense: the principal term $-2a\partial_x^{l+1}F$ paired against $\partial_x^lF$ gives $\int a_x|\partial_x^lF|^2$, the other terms contain at most $l$ derivatives of $F$ and $l+1$ of $a$, and the dispersive term is skew-adjoint. Constants are independent of the circle length. The computation and its forward/backward integration extend by approximation to the linear differences below whenever the norms on the right are finite.

For two solutions, $w=u-v$ solves the linear equation with $a=\frac12(u+v)$ and $G=0$. By \eqref{eq:linear-energy} and \autoref{prop:periodic},
\[
 \|u(t)-v(t)\|_{H^k}\le C_{k,T}\|u(0)-v(0)\|_{H^k}\qquad(|t|\le T),
\]
so a smooth initial family depends Lipschitz continuously on parameters in each fixed physical $H^k$. In a phase direction let $h\ne0$ and
\[
 F_h=\frac{U_j(t,\theta+he_i,x)-U_j(t,\theta,x)}{h},\qquad
 a_h=\frac{U_j(t,\theta+he_i,x)+U_j(t,\theta,x)}{2}.
\]
Then $F_h$ solves the same linear equation, $\|F_h(0)\|_{H^k}\le C_k$ uniformly in small $h$, and $a_h\to U_j$ in every $\Cb k$ by the preceding $H^{k+1}$ convergence. For two increments,
\[
 (F_h-F_{h'})_t=A(F_h-F_{h'})-2\partial_x\bigl(a_h(F_h-F_{h'})\bigr)
 -2\partial_x\bigl((a_h-a_{h'})F_{h'}\bigr),
\]
\[
 \|-2\partial_x((a_h-a_{h'})F_{h'})\|_{H^k}
 \le C_k\|a_h-a_{h'}\|_{\Cb{k+1}}\|F_{h'}\|_{H^{k+1}}\to0 .
\]
Hence \eqref{eq:linear-energy} gives convergence of $(F_h)$ in $C_tH^k$ for every $k$, uniformly for parameters in compact sets, and the first phase derivatives are continuous with
\[
 \partial_t\partial_{\theta_i}U_j=A\partial_{\theta_i}U_j-2\partial_x(U_j\partial_{\theta_i}U_j).
\]
Inductively, for $\alpha\ne0$ and $F_\alpha=\partial_\theta^\alpha U_j$,
\[
 \partial_tF_\alpha=AF_\alpha-2\partial_x(U_jF_\alpha)+G_\alpha,\qquad
 G_\alpha=-\partial_x\!\!\sum_{0<\gamma<\alpha}\!\binom\alpha\gamma F_\gamma F_{\alpha-\gamma},
\]
the sum over componentwise subindices other than $0,\alpha$. A difference quotient of $F_\alpha$ satisfies the same equation, with $F_\alpha$ translated and the source given by the corresponding difference quotient of $G_\alpha$; the lower-order terms converge in every $C_tH^k$ by induction and Sobolev product bounds on the fixed circle. Uniform bounds with one extra derivative, as at first order, give convergence and continuity of the next derivative, and the equation gives time regularity. This justifies all phase differentiations below.

\subsection{A uniform bound on the phase gradient}\label{sec:phase-gradient}
\begin{proposition}\label{prop:phase-gradient}
If $|\omega_j|\le b$, $\|u_0\|_{C^{10}(\T^\nu)}\le B$ and $u_0$ is smooth, then
\begin{equation}\label{eq:phase-gradient}
 \sup_{|t|\le T}\|u_j(t)\|_{C^1(\T^\nu)}\le C_{\nu,b,B,T}
\end{equation}
independently of the rational period.
\end{proposition}
\begin{proof}
For $R\ge1$ construct $U_R(t,\theta,x)$ on the circle of length $8R$ from the data $\beta(x/R)u_0(\theta+\omega_j x)$ on $[-4R,4R]$ as in Section~\ref{sec:physical}. Write $v_R(t,\theta)=U_R(t,\theta,0)$. The chain and product rules bound the initial physical $\Cb{10}$ norms of $U_j,U_R$ uniformly in the phase, $j$ and $R$. Then \autoref{prop:periodic} supplies uniform physical $\Cb8$ bounds on the time strip. Since the data agree on $[-R,R]$, \autoref{prop:two-stage} gives
\begin{equation}\label{eq:phase-vr-approx}
 \sup_{|t|\le T}(\|v_R(t)-u_j(t)\|_\infty+\|v_{2R}(t)-v_R(t)\|_\infty)\le CR^{-20/17}.
\end{equation}
Here the norms in $\theta$ are supremum norms.

Let $W_i=\partial_{\theta_i}U_R$, $Z_{il}=\partial_{\theta_i}\partial_{\theta_l}U_R$. Their equations are
\[
 (W_i)_t=AW_i-2\partial_x(U_RW_i),\qquad
 (Z_{il})_t=AZ_{il}-2\partial_x(U_R Z_{il})-2\partial_x(W_iW_l).
\]
By the product and chain rules and the support at the initial time, their initial unnormalized norms are $\|W_i(0)\|_{H^2}+\|Z_{il}(0)\|_{H^1}\le CR^{1/2}$.

At every time, \eqref{eq:linear-energy} at order two with $G=0$ gives $\|W_i(t)\|_{H^2}\le CR^{1/2}$. The embedding $H^1\hookrightarrow L^\infty$ has a constant independent of the circle of length $8R$ with the unnormalized norm, by \eqref{eq:sobolev-interval} on unit intervals. Applying this also to $\partial_x W_i$, Leibniz bounds $\|\partial_x(W_iW_l)\|_{H^1}\le C\|W_i\|_{H^2}\|W_l\|_{H^2}\le CR$. Use \eqref{eq:linear-energy} at order one to get $\sup_{|t|\le T}\|Z_{il}(t)\|_{H^1}\le CR$ (since $R\ge1$). Evaluating at $x=0$ yields $\|\nabla_\theta^2v_R\|_\infty\le CR$. At $R=1$ the $W_i$ estimates give $\|\nabla_\theta v_1\|_\infty\le C$.

Apply the one-dimensional supremum interpolation estimate on each coordinate circle to $F=v_{2R}-v_R$:
\[
 \|\nabla_\theta F\|_\infty\le C_\nu(\|F\|_\infty+\|F\|_\infty^{1/2}\|\nabla_\theta^2F\|_\infty^{1/2}).
\]
The estimate follows, for example, by writing a forward difference of size $a\le1$ with an error bounded by $a\|\partial_{\theta_i}^2F\|_\infty/2$, then minimizing over $a$. Using \eqref{eq:phase-vr-approx} gives $CR^{-3/34}$, summable along $R=2^l$. Since the values converge uniformly to $u_j$ and their first derivatives converge uniformly, the limiting derivatives are those of $u_j$, with norm bounded by the sum of the series and the bound for $v_1$. The amplitude is bounded by the periodic estimate at order zero.
\end{proof}

\subsection{Same-order energy and joint frequency limits}
We give the difference estimates explicitly, including the single derivative loss in the top-order difference. On the phase torus, the Fourier $H^r$ energy at integer $r\ge0$ is exactly the sum of differentiated energies with weights $\binom rk k!/\alpha!$ for $|\alpha|=k\le r$, by the multinomial formula for $(1+|n|^2)^r$. For $r\ge1$, integer-order interpolation and Leibniz give
\begin{align}
 \|[\partial_\theta^\alpha,a]\partial_\omega z\|_2
 &\le C_{r,\nu}|\omega|(\|\nabla_\theta a\|_\infty\|z\|_{H^r}+\|a\|_{H^r}\|\nabla_\theta z\|_\infty),\quad |\alpha|\le r,\label{eq:phase-comm}\\
 \|az\|_{H^r}&\le C_{r,\nu}(\|a\|_\infty\|z\|_{H^r}+\|a\|_{H^r}\|z\|_\infty).\label{eq:tame}
\end{align}
For \eqref{eq:phase-comm} with $|\alpha|=k\ge2$, the term indexed by $0<\gamma\le\alpha$ has the form
\[
 \partial^{\gamma-1}\nabla a\ \partial^{k-\gamma}\nabla z,
\]
with derivative orders $|\gamma|-1$ and $k-|\gamma|$ on $\nabla a$ and $\nabla z$ respectively. H\"older with exponents $2(k-1)/(|\gamma|-1)$ and $2(k-1)/(k-|\gamma|)$ (infinite when a denominator vanishes), together with Gagliardo--Nirenberg,
\[
 \|\partial^lg\|_{L^{2(k-1)/l}}\le C\|g\|_\infty^{1-\frac{l}{k-1}}\|g\|_{H^{k-1}}^{\frac{l}{k-1}},
\]
bounds the product by the two expressions in \eqref{eq:phase-comm}; the weighted arithmetic--geometric mean absorbs the sum. The cases $k=0,1$ are direct. For \eqref{eq:tame} the same argument at order $k$ uses orders $|\gamma|$, $k-|\gamma|$ and exponents $2k/|\gamma|$, $2k/(k-|\gamma|)$; $k=0$ is immediate. These are fixed-torus inequalities with constants depending only on $r,\nu$.

For $v_t=A_\omega v-2v\partial_\omega v$, the operator $A_\omega$ is skew and commutes with every $\partial_\theta^\alpha$, and the leading term satisfies
\[
 -2\int v\,\partial_\omega(\partial_\theta^\alpha v)\,\partial_\theta^\alpha v
 =\int(\partial_\omega v)|\partial_\theta^\alpha v|^2
 \le|\omega|\|\nabla_\theta v\|_\infty\|\partial_\theta^\alpha v\|_2^2 .
\]
Applying \eqref{eq:phase-comm} to the remainder, summing over $|\alpha|\le r$ and passing from the squared norm to an integrated norm estimate gives
\begin{equation}\label{eq:phase-energy}
 \left|\frac{d}{dt}\|v(t)\|_{H^r}\right|\le C_{r,\nu}|\omega|\|\nabla_\theta v(t)\|_\infty\|v(t)\|_{H^r}.
\end{equation}

For $s>\nu/2+10$, $H^s\hookrightarrow C^{10}$. Thus \eqref{eq:phase-gradient} and Gronwall give for smooth rational solutions, uniformly for $|\omega|+\|v_0\|_{H^s}\le B$,
\begin{equation}\label{eq:phase-Hr}
 \sup_{|t|\le T}\|v(t)\|_{H^r}\le C_{r,s,\nu,B,T}\|v_0\|_{H^r},\qquad r\ge s\ \text{integer}.
\end{equation}
In particular the factor multiplying the higher norm is independent of that higher initial norm.

Consider smooth rational solutions $v,w$ at frequencies $\omega,\omega'$, respectively, and $z=v-w$. Then
\begin{equation}\label{eq:phase-difference}
 z_t=A_\omega z-2v\partial_\omega z-2z\partial_\omega w+G,
 \qquad G=(A_\omega-A_{\omega'})w-(\partial_\omega-\partial_{\omega'})(w^2).
\end{equation}
Under the uniform order-$s$ bounds from \eqref{eq:phase-Hr}, the order-$s-1$ differentiated energy is bounded by $C\|z\|_{H^{s-1}}+\|G\|_{H^{s-1}}$ in the integrated norm sense. Indeed, apply \eqref{eq:phase-comm} and integrate the principal term by parts, while $\|z\partial_\omega w\|_{H^{s-1}}\le C\|z\|_{H^{s-1}}\|w\|_{H^s}$. This uses $s-1>\nu/2+1$. At order $s$, the transport commutator is bounded by $C\|z\|_{H^s}$, and \eqref{eq:tame} bounds the remaining product by
\[
 C|\omega|\bigl(\|\nabla_\theta w\|_\infty\|z\|_{H^s}+\|w\|_{H^{s+1}}\|z\|_{H^{s-1}}\bigr).
\]
These bounds give, for $X_r=\sup_{|t|\le T}\|z(t)\|_{H^r}$ and $Y_r=\int_{-T}^T\|G(t)\|_{H^r}\,dt$,
\begin{align}
 X_{s-1}&\le C(\|z(0)\|_{H^{s-1}}+Y_{s-1}),\label{eq:phase-diff-low}\\
 X_s&\le C(\|z(0)\|_{H^s}+\sup_{|t|\le T}\|w(t)\|_{H^{s+1}}X_{s-1}+Y_s).\label{eq:phase-diff-top}
\end{align}
Constants depend only on the bounded order-$s$ data, bounded frequencies, $T,s,\nu$. Integration of the absolute derivative estimate for a regularized norm proves both estimates in either time direction.

Write $P_N$ for the phase Fourier projection to $|n|\le N$. For the same frequency and initial data $v_0,P_Nv_0$, $G=0$ and $\|w\|_{C_tH^{s+1}}\le C N\|v_0\|_{H^s}$ by \eqref{eq:phase-Hr}. Since $N\|(I-P_N)v_0\|_{H^{s-1}}\le\|(I-P_N)v_0\|_{H^s}$, we obtain
\begin{equation}\label{eq:phase-smoothing}
 \|\Phi_\omega(v_0)-\Phi_\omega(P_Nv_0)\|_{C([-T,T];H^s)}\le C\|(I-P_N)v_0\|_{H^s}.
\end{equation}
For different frequencies the elementary inequality $|a|a-|b|b$ in absolute value is at most $(|a|+|b|)|a-b|$. Therefore for $|\omega|,|\omega'|\le b$,
\begin{equation}\label{eq:frequency-symbol-difference}
 \|(A_\omega-A_{\omega'})w\|_{H^r}\le 2b|\omega-\omega'|\|w\|_{H^{r+2}}.
\end{equation}
Also $\| (\partial_\omega-\partial_{\omega'})(w^2)\|_{H^r}\le |\omega-\omega'|\|w^2\|_{H^{r+1}}$. If the datum of $w$ is supported on $|n|\le N$, \eqref{eq:phase-Hr} bounds $\|w\|_{C_t H^{s+l}}\le C_l N^l$ for $l=1,2$. Then $Y_{s-1}\le CN|\omega-\omega'|$ and $Y_s\le CN^2|\omega-\omega'|$, and \eqref{eq:phase-diff-low}--\eqref{eq:phase-diff-top} yield
\begin{equation}\label{eq:frequency-truncated}
 X_s\le C\bigl(\|z(0)\|_{H^s}+N\|z(0)\|_{H^{s-1}}+N^2|\omega-\omega'|\bigr).
\end{equation}

If desired, the same energy at $r=s-2$, with both solutions only uniformly bounded in $H^s$, gives $X_{s-2}\le C(\|z(0)\|_{H^{s-2}}+|\omega-\omega'|)$. This time the forcing is bounded using \eqref{eq:frequency-symbol-difference} at $r=s-2$ and no cutoff. Only the full dispersive symbol is compared; there is no continuity assumption on the sign multiplier at a resonance.

\begin{proof}[Proof of \autoref{thm:main}]
Choose rational $\omega_j\to\omega$ and smooth real $u_{0,j}\to u_0$ in $H^s$. The solutions $v_j$ have uniform order-$s$ bounds on $[-T,T]$, and their tails are equi-small:
\[
 \sup_j\|(I-P_N)u_{0,j}\|_{H^s}\to0\qquad(N\to\infty);
\]
indeed, finitely many coefficients have vanishing tail, and the remaining ones are dominated by the corresponding tail of $u_0$. By \eqref{eq:phase-smoothing}, applied to $u_{0,j}$ and its truncation, and \eqref{eq:frequency-truncated}, applied to the truncated data,
\[
 \begin{aligned}
 \|v_j(t)-v_k(t)\|_{H^s}
 &\le C\Big(\|(I-P_N)u_{0,j}\|_{H^s}+\|(I-P_N)u_{0,k}\|_{H^s}\\
 &\qquad +\|P_N(u_{0,j}-u_{0,k})\|_{H^s}
 +N\|P_N(u_{0,j}-u_{0,k})\|_{H^{s-1}}
 +N^2|\omega_j-\omega_k|\Big)\qquad(|t|\le T).
 \end{aligned}
\]
Choosing $N$ first and then $j,k$ large makes $(v_j)$ Cauchy in $C([-T,T];H^s)$; interleaving two approximation sequences gives independence of the limit, the limits on different strips agree, and the uniform bound passes to the limit.

The bounds $\|A_\omega v\|_{H^{s-2}}\le|\omega|^2\|v\|_{H^s}$ and \eqref{eq:frequency-symbol-difference} give convergence of the dispersive terms in $C([-T,T];H^{s-2})$, and the product estimate with convergence of the frequencies gives convergence of the nonlinear terms there; the integrated equation then gives $C^1$ time regularity in $H^{s-2}$.

At fixed $\omega$ the difference $z=v-w$ solves $z_t=A_\omega z-\partial_\omega((v+w)z)$, hence
\[
 \frac12\frac{d}{dt}\|z\|_2^2=-\frac12\int\partial_\omega(v+w)z^2\,d\mu .
\]
The stated regularity justifies the pairing and integration by parts; Gronwall in both directions gives uniqueness and hence the group law. Estimates \eqref{eq:phase-smoothing} and \eqref{eq:frequency-truncated} extend to the constructed limits by approximating frequency and datum together; the same uniform-tail argument and fixed-$N$ estimate give joint continuity, and the uniform order-$s$ bound gives the bounded-set assertion.

Finally, $v\in C_tC^{10}$ and $v_t\in C_tC^8$ by Sobolev embedding. On phase Fourier polynomials, the symbols give
\[
 A\bigl(v(\theta+\omega\cdot)\bigr)(x)=(A_\omega v)(\theta+\omega x),
\]
even if some $\omega\cdot n=0$; approximation in $H^s$, \eqref{eq:A-bound} and the multiplier bound into $H^{s-2}$ extend this identity to the solution. The restricted initial datum lies in $W^{6,\infty}$ and the restriction lies in the uniqueness class of \autoref{thm:finite}. This proves the identification at every phase origin; strong phase convergence and the mean-value estimate in $\theta$ also give uniform convergence of physical restrictions on bounded $(t,x)$ strips when the frequencies vary.
\end{proof}

\subsection{Polynomial bounds for lower phase norms}\label{sec:phase-polynomial}
The two-stage comparison is one way to obtain the phase gradient on bounded time intervals. We give an additional direct estimate with explicit time dependence. It also recovers the polynomial lower-norm growth conclusion of the handwritten precursor without the anisotropic peak argument. This subsection is not needed for the construction of the flow.

\begin{lemma}[Phase derivatives of the orbit Poisson extension]\label{lem:phase-poisson}
Let $u_j$ be a smooth rational family, $|\omega_j|\le b$, and $P_{j,y}=e^{-y|D_{\omega_j}|}$ for $y>0$. For each integer $K\ge0$, $0<y\le1$, and $\tau=1+|t|$,
\begin{equation}\label{eq:Poisson-phase}
 \|P_{j,y}u_j(t)\|_{C^K(\T^\nu)}\le C_{K,\nu,b,\|u_0\|_{\W^K}}\tau^{K+1}y^{-K-1}.
\end{equation}
\end{lemma}
\begin{proof}
The zero frequency vector is immediate. Otherwise fix a physical period, repeated if necessary so its spacing $h$ satisfies $h\tau\le1$. Use the $\mathcal H$ notation on this circle and suppress the phase index in the operators. Set $V_\theta=\mathcal Q_\theta^* S\mathcal Q_\theta=e^{-ith^2}Se^{-2ithL(0,\theta)}$ and $W=e^{-ith^2}Se^{-2ithD_x}$. With $z=e^{-hy}$, write $R_\theta=(I-zV_\theta^*)^{-1}$ and $R_{\rm free}=(I-zW^*)^{-1}$. The Hardy evaluation formula at physical point $iy$ is
\begin{equation}\label{eq:poisson-eval}
 f_1^\theta(t,iy)=\langle R_\theta f_1^\theta(0),1\rangle,
 \qquad f_1^\theta(0)=-\Pi(u_0(\theta+\omega_j\cdot)).
\end{equation}
Indeed the $k$th Hardy coefficient at time $t$ is $\langle(S^*)^k\mathcal Q_\theta f_1^\theta(0),\mathcal Q_\theta1\rangle=\langle(V_\theta^*)^kf_1^\theta(0),1\rangle$; multiply by $z^k$ and sum. Since $\mathcal Q_\theta1=1$, the vectors $V_\theta^k1$ are orthonormal, yielding
\[
 \|R_\theta\|_{\op}\le(1-z)^{-1},\qquad
 \|R_\theta^*1\|_{2,\rm av}=(1-z^2)^{-1/2}.
\]

On the free side, $W^*$ shifts a monomial $e^{ilhx}$ to the next lower mode with a unimodular coefficient and kills the constant. Thus $R_{\rm free}e^{ilhx}$ is a finite sum of distinct modes with coefficients of magnitudes $1,z,\ldots,z^l$. Its $L^2$ norm is at most $(1-z^2)^{-1/2}$ and its constant coefficient has magnitude at most one. Grouping the phase Fourier coefficients of $u_0$ by physical frequency and using the triangle inequality gives, for $|\alpha|\le K$,
\begin{align*}
 \|R_{\rm free}\partial_\theta^\alpha f_1^\theta(0)\|_{2,\rm av}&\le (1-z^2)^{-1/2}\|u_0\|_{\W^K},\\
 |\langle R_{\rm free}\partial_\theta^\alpha f_1^\theta(0),1\rangle|&\le\|u_0\|_{\W^K}.
\end{align*}
Absolute convergence also justifies the differentiations of the initial vector. Repeating the period can introduce zero coefficients on the new lattice but leaves these estimates unchanged.

The Duhamel bound from the proof of \autoref{lem:localized-moments}, now in $\theta$, gives for $1\le|\alpha|\le K$,
\[
 \|\partial_\theta^\alpha V_\theta^*\|_{\op}\le C_K h|t|,
 \qquad \|V_\theta^*-W^*\|_{\op}\le C_K h|t|.
\]
For the second bound apply the two-operator Duhamel formula between $L(0,\theta)$ and $D_x$. For the first, all differentiated potential norms are bounded by $\|u_0\|_{\W^K}$ and $h|t|\le1$. We use the resolvent identity
\[
 R_\theta=R_{\rm free}+R_\theta z(V_\theta^*-W^*)R_{\rm free}.
\]

When $k$ phase derivatives fall on the second term applied to $f_1^\theta(0)$, differentiating inverses by $\partial R_\theta=R_\theta z(\partial V_\theta^*)R_\theta$ leaves, in each summand, a leftmost $R_\theta$, $l\le k$ additional $R_\theta$ factors, $l$ differentiated shifts, one difference $V_\theta^*-W^*$ or its derivative, and the final $R_{\rm free}$ on an initial derivative. After pairing with $1$, bound the leftmost factor by $\|R_\theta^*1\|$ and the rightmost by the estimate on the initial vector. Each such scalar term is bounded by
\[
 C_K(1-z^2)^{-1}\,(h|t|)\left(\frac{h|t|}{1-z}\right)^l
 \le C_K\tau^{k+1}y^{-k-1},
\]
since $1-z\ge c h y$. Together with the free term this proves the bound for \eqref{eq:poisson-eval} and its derivatives.

On the orbit, $P_{j,y}u_j(t,\theta)=-2\Re f_1^\theta(t,iy)-(P_{0,j}u_0)(\theta)$ since $f_1^\theta=-\Pi U_j$ and the orbit mean is conserved. The mean term is bounded in $C^K$ by $\|u_0\|_{\W^K}$. This proves the claim.
\end{proof}

\begin{proposition}[Polynomial lower-norm bounds]\label{prop:poly-phase}
For the solutions of \autoref{thm:main}, $\|\nabla_\theta v(t)\|_\infty\le C(1+|t|)^4$ on bounded sets of frequencies and initial $H^s$ norms, for all $t$. If $s\ge8\nu^2+32$ and $r=\nu/2+2$, set $K=2\lceil r\rceil$ and $m=K+2$. Then $\|v(t)\|_{H^r}\le C(1+|t|)^{m+1}$. In particular for $s>\nu/2+10$,
\[
 \|v(t)\|_{H^s}\le \|u_0\|_{H^s}\exp\bigl(C((1+|t|)^5-1)\bigr).
\]
\end{proposition}
\begin{proof}
First take smooth rational data and abbreviate $P_y=P_{j,y}$. For even $m\ge2$ put $S_y=I-(I-P_y)^m=\sum_{l=1}^m(-1)^{l+1}\binom ml P_{ly}$, $0<y\le1/m$. The Poisson operators act as contractions on $L^\infty$, since they are convolution by the positive periodic Poisson kernel along each orbit. The identity $I-P_y=\int_0^yP_a|D_{\omega_j}|\,da$ on smooth functions and the semigroup law give
\[
 \|(I-S_y)u_j(t)\|_\infty\le y^m\||D_{\omega_j}|^m u_j(t)\|_\infty\le C y^m\tau^{m+1}.
\]
The last step uses $|D_{\omega_j}|^m=(-1)^{m/2}\partial_{\omega_j}^m$ and \autoref{prop:periodic} with initial physical $\Cb{m+2}$ norm bounded by the phase $C^{m+2}$ norm and the frequency bound. By \eqref{eq:Poisson-phase}, $\|S_yu_j(t)\|_{C^K}\le C\tau^{K+1}y^{-K-1}$.

For the gradient choose $K=2$, $m=4$ and $y_a=2^{-a}/4$, $a\ge0$. The dyadic differences have supremum norm $O(\tau^5y_a^4)$ and $C^2$ norm $O(\tau^3 y_a^{-3})$ by the two estimates. The coordinate-circle interpolation inequality in the proof of \autoref{prop:phase-gradient} gives a bound $C(\tau^5 y_a^4+\tau^4y_a^{1/2})$ for the gradients.

To track the time exponent in the term linear in $y_a^{1/2}$, use the alternative elementary bound $\|\nabla F\|_\infty\le C\|\nabla^2 F\|_\infty$ on coordinate circles (each first derivative has zero coordinate mean). Together the two bounds imply $\|\nabla F\|_\infty\le C\|F\|_\infty^{1/2}\|\nabla^2 F\|_\infty^{1/2}$: when the derivative scale that balances the forward difference estimate exceeds one, apply the zero-mean bound. Thus each difference contributes at most $C\tau^4 y_a^{1/2}$ and the first term $S_{1/4}u_j$ has $C^1$ norm at most $C\tau^3$ by the $C^2$ estimate. Summing and identifying the uniform limit proves the gradient bound. The initial norms here are controlled by $H^s$ for $s>\nu/2+10$.

For the $H^r$ bound use $K,m$ in the statement. For $y_a=2^{-a}/m$, Fourier interpolation on the fixed phase torus bounds the $H^r$ norm of the dyadic difference by
\[
 C(\tau^{m+1}y_a^m)^{1-r/K}(\tau^{K+1}y_a^{-K-1})^{r/K}.
\]
Here we used $\|\cdot\|_2\le\|\cdot\|_\infty$ and $\|\cdot\|_{H^K}\le C\|\cdot\|_{C^K}$. Since $r/K\le1/2$, the exponent of $y_a$ is at least $(m-K-1)/2=1/2$ and the time factor is at most $\tau^{m+1}$. The starting term $S_{1/m}u_j$ has $H^r$ norm $O(\tau^{K+1})$. The series converges in $H^r$, with limit identified by convergence in $L^2$. The initial $C^{m+2}$ and $\W^K$ norms are controlled by the indicated $H^s$ bound. Both estimates pass to arbitrary frequencies and $H^s$ data via the strong convergence of the rational approximation in \autoref{thm:main}. Finally apply \eqref{eq:phase-energy} at order $s$ to the smooth rational approximations with the polynomial gradient bound and pass to the same strong limit. This yields the stated exponential bound, forward and backward in time.
\end{proof}

\section{A Liouville counterexample to time almost periodicity}\label{sec:non-almost-periodic-counterexample}
For $\rho>0$, let $\mathcal A_\rho^0$ be the real Banach space of mean-zero phase Fourier series with $\|f\|_{\mathcal A_\rho}=\sum_n e^{\rho|n|}|\widehat f(n)|<\infty$. Reality is the condition $\widehat f(-n)=\overline{\widehat f(n)}$. This space embeds continuously into every $H^s$, so the solutions with these data are smooth on compact time strips by \autoref{thm:main} and uniqueness. Here $\|\cdot\|_2$ uses normalized phase Haar measure and $P_{>N}=I-P_N$.

\begin{theorem}[A nonprecompact orbit at a fixed frequency]\label{thm:fixed-liouville-noncompact}
Let $\nu\ge2$, $\rho>0$, $\varepsilon>0$, and $\mathcal O\subset\R^\nu\setminus\{0\}$ be nonempty and open. There are $\omega\in\mathcal O$ and $f\in\mathcal A_\rho^0$ with $0<\|f\|_{\mathcal A_\rho}<\varepsilon$, $\widehat f(e_j)\ne0$ for each coordinate vector $e_j$, and
\[
 \omega\cdot n\ne0\quad(n\ne0),\qquad
 \limsup_{|n|\to\infty}\frac{\log^+(1/|\omega\cdot n|)}{|n|}=\infty.
\]
For $v(t)=\Phi_\omega(f)(t)$ and each $N\ge1$ there is an integer $t_N>N$ with
\begin{equation}\label{eq:counterexample-escape}
 \|P_{>N}v(t_N)\|_2>\tfrac12\|f\|_2.
\end{equation}
In particular the positive-time orbit is not relatively compact in phase $L^2$, and $\limsup_{t\to\infty}\|v(t)\|_{H^r}=\infty$ for every $r>0$. Neither $t\mapsto v(t)$ in phase $L^2$ nor $t\mapsto v(t,\omega\cdot)$ in $C_b(\R)$ is Bohr almost periodic in time.
\end{theorem}

\begin{lemma}[Averaged low-mode decay at rational frequencies]\label{lem:counterexample-average}
Let $\omega=hk$, $h>0$, with $k\in\Z^\nu$ primitive, take $0\ne\ell\in\Z^\nu$ orthogonal to $k$, and let $a(\theta)=\cos(\ell\cdot\theta)$. Let $f$ be real, smooth, and mean zero. If $q_*(N)=\min_{0<|n|\le N}|\omega\cdot n|>0$, then, for $\delta>0$,
\begin{equation}\label{eq:counterexample-average}
 \frac1{2\delta}\int_{-\delta}^{\delta}\|P_N\Phi_\omega(f+\eta a)(t)\|_2^2\,d\eta
 \le C d_N\|f\|_\infty^2(1+\delta|t|q_*(N))^{-1/3},
\end{equation}
where $d_N=\#\{n\in\Z^\nu:0<|n|\le N\}$.
\end{lemma}
\begin{proof}
Write $v(t)=\Phi_\omega(f)(t)$. For fixed $\theta$, skew-adjointness and integration by parts on the circle of $\varphi$ give conservation of $\|v(t,\theta+k\varphi)\|_{L^2(d\mu_1(\varphi))}$, where $d\mu_1$ is normalized circle measure. Thus the layer $g_m(t,\theta)=\int v(t,\theta+k\varphi)e^{-im\varphi}\,d\mu_1(\varphi)$ is bounded in modulus by $\|f\|_\infty$. Since $a$ is constant on each orbit, the Galilean formula there is
\[
 \Phi_\omega(f+\eta a)(t,\theta)=\eta a(\theta)+v(t,\theta-2t\eta a(\theta)\omega).
\]
Indeed on a fixed orbit, adding the constant $c$ to a translated solution $u(t,x-2ct)$ gives a solution with datum $u(0,x)+c$ by differentiating and using $Ac=0$. Orbit uniqueness and phase covariance give the displayed identity.

For $0<|n|\le N$, set $q_n=\omega\cdot n$ and $m=k\cdot n\ne0$. The direct coefficient of $\eta a$ vanishes, since $|\ell|>N$. Insert an average of the remaining coefficient over translations $\theta\mapsto\theta+k\varphi$ by Haar invariance; the factor $e^{-in\cdot(\theta+k\varphi)}$ contributes $e^{-im\varphi}$. Changing the integration variable in the circle from $\varphi$ to $\varphi-2t\eta a(\theta)h$ gives
\[
 \widehat{\Phi_\omega(f+\eta a)}(t,n)=\int g_m(t,\theta)e^{-in\cdot\theta}e^{-2it\eta q_n a(\theta)}\,d\mu(\theta).
\]

After squaring and averaging, Fubini introduces the factor $\sin b/b$ with $b=2t\delta q_n(a(\theta)-a(\theta'))$, continuously defined at zero. The average of the squared coefficient is at most $\|f\|_\infty^2$ times
\[
 \int_{\T^{2\nu}}\min\left\{1,\frac{1}{2\delta |tq_n|\,|a(\theta)-a(\theta')|}\right\}\,d\mu(\theta)d\mu(\theta').
\]
Use the bound one when $t=0$. Haar measure pushes forward by $\ell\cdot\theta$ to normalized circle measure, and uniformly in $c\in[-1,1]$ the measure of $|\cos x-c|\le d$ is at most $C\sqrt d$ for $0<d\le1$, by integrating the density $\pi^{-1}(1-s^2)^{-1/2}$ on intervals of length at most $2d$.

Splitting according to $|a(\theta)-a(\theta')|\le d$ bounds the integral by $C\sqrt d+(2\delta|tq_n|d)^{-1}$. For $\delta|tq_n|\ge1$ take $d=(\delta|tq_n|)^{-2/3}$; otherwise use the trivial bound. The zero coefficient vanishes since the phase mean is conserved and $f,a$ have zero mean. Summing the nonzero modes proves the estimate.
\end{proof}

\begin{proof}[Proof of \autoref{thm:fixed-liouville-noncompact}]
In the Baire space $X=\mathcal O\times(\mathcal A_\rho^0\setminus\{0\})$, put
\[
 \mathcal U_N=\bigcup_{\tau\in\N,\ \tau>N}\{(\omega,f):\|P_{>N}\Phi_\omega(f)(\tau)\|_2>\tfrac12\|f\|_2\}.
\]
Each $\mathcal U_N$ is open by joint continuity at each fixed integer time.

For density, let a nonempty product neighborhood be given. Since the complement of the finitely many hyperplanes $\{\omega:\omega\cdot n=0\}$, $0<|n|\le N$, is open dense, and the rationals are dense, the frequency component contains a rational $\omega_0=hk$ with $\omega_0\cdot n\ne0$ for $0<|n|\le N$. Pick $f$ in the data component, $0\ne\ell\in\Z^\nu$ orthogonal to $k$, and put $a(\theta)=\cos(\ell\cdot\theta)$; then $\|a\|_{\mathcal A_\rho}<\infty$ and $\|a\|_2\le1$. Choose $0<\delta\le\|f\|_2/4$ so small that $f+\eta a$ lies in the data neighborhood for $|\eta|\le\delta$. For some integer $\tau>N$, \eqref{eq:counterexample-average} at time $\tau$ gives
\[
 \frac1{2\delta}\int_{-\delta}^{\delta}\|P_N\Phi_\omega(f+\eta a)(\tau)\|_2^2\,d\eta
 <\frac1{16}\|f\|_2^2 ,
\]
so some $\eta$ satisfies
\[
 \|P_N\Phi_\omega(f+\eta a)(\tau)\|_2<\tfrac14\|f\|_2,
 \qquad
 \|f+\eta a\|_2\ge\|f\|_2-\delta\ge\tfrac34\|f\|_2 .
\]
Phase $L^2$ mass is conserved: since $A_\omega$ is skew-adjoint and $v\partial_\omega(v^2)=\frac13\partial_\omega(v^3)$,
\[
 \frac12\frac{d}{dt}\|v(t)\|_2^2=-\int v\,\partial_\omega(v^2)\,d\mu
 =-\frac13\int\partial_\omega(v^3)\,d\mu=0 .
\]
By Parseval,
\[
 \|P_{>N}\Phi_\omega(f+\eta a)(\tau)\|_2^2
 =\|f+\eta a\|_2^2-\|P_N\Phi_\omega(f+\eta a)(\tau)\|_2^2
 >\Bigl(1-\frac{1/16}{9/16}\Bigr)\|f+\eta a\|_2^2
 >\tfrac14\|f+\eta a\|_2^2 .
\]
Hence $(\omega,f+\eta a)\in\mathcal U_N$, proving density.

For $0\ne n\in\Z^\nu$ the set $\{\omega\in\mathcal O:\omega\cdot n\ne0\}$ is open dense, and so is, for $M,K\ge1$,
\[
 \bigcup_{|n|\ge K}\{\omega\in\mathcal O:0<|\omega\cdot n|<e^{-M|n|}\}:
\]
in an open ball take a nonzero rational frequency, an integer $n$ of length at least $K$ orthogonal to it, and a small nonzero perturbation along $n$. Likewise $\{\widehat f(e_j)\ne0\}$ are open dense in the data component by continuity of coefficient evaluation and small cosine perturbations. Baire's theorem applied to all these sets and the $\mathcal U_N$ gives a dense intersection in $X$, which meets $0<\|f\|_{\mathcal A_\rho}<\varepsilon$. Thus one single pair satisfies all escape and arithmetic conditions.

In a relatively compact subset of $L^2$ the Fourier tails are uniformly small: a finite $\varepsilon$-net and $\|P_{>N}\|_{2\to2}\le1$ give $\sup_v\|P_{>N}v\|_2\le\varepsilon$ for $N$ large. Hence \eqref{eq:counterexample-escape} excludes relative compactness, and
\[
 \limsup_{t\to\infty}\|v(t)\|_{H^r}=\infty\qquad(r>0)
\]
follows by multiplying \eqref{eq:counterexample-escape} by $\langle N\rangle^r$. Since a Banach-valued Bohr almost periodic function has relatively compact range, the phase orbit is not Bohr almost periodic in time.

Finally, $x\mapsto\omega x$ is dense in $\T^\nu$, so
\[
 \|v(t,\omega\cdot)-v(t',\omega\cdot)\|_\infty
 =\|v(t)-v(t')\|_\infty\ge\|v(t)-v(t')\|_2 .
\]
Relative compactness of the physical orbit would therefore imply relative compactness of the phase orbit; hence the physical orbit is not Bohr almost periodic in time either.
\end{proof}

\begin{remark}
The proof does not give a formula for the selected pair, nor does it imply growth at a prescribed Diophantine frequency. It also forces growth of the extended analytic Wiener norms at every fixed positive width along the escape sequence, without any assertion of loss of analyticity at a finite time. Spatial and temporal almost periodicity concern different orbits.
\end{remark}

\section*{Formalization and reproducibility}\label{sec:formalization}
The accompanying Lean 4 development is publicly available in the \href{\leanrepo}{formalization repository} \cite{wang2026formalization}. It covers \autoref{thm:physical}, \autoref{thm:locality}, \autoref{cor:ap}, \autoref{thm:finite} and \autoref{thm:main}; the counterexample of \autoref{thm:fixed-liouville-noncompact} is not formalized. The repository reports a successful \texttt{lake build} with Lean 4.35.0 and Mathlib v4.35.0, with no \texttt{sorry}/\texttt{admit} in the two main source files. The Benjamin--Ono part is not axiom-free: it uses two explicitly named project axioms, corresponding to the periodic smooth existence theory and to smooth dependence on finite-dimensional parameters at fixed period, together with one character-separation axiom in the Pontryagin adapter. Their precise statements and the per-theorem axiom audit are recorded in the repository.

\section*{Disclosure of AI assistance}

All mathematical derivations in this paper were produced mostly by ChatGPT (5.6sol, 6.0Astra, 6.1Astra, 6.2Astra). The human author's role was to provide guidance and direction: posing the problems, selecting strategies, pointing to relevant literature and intermediate targets, and evaluating the AI's output. The author then digested the AI's proofs, checked their soundness, and rewrote the arguments and exposition in the present form, and is solely responsible for the content. The main results were additionally formalized in Lean~4 by ChatGPT (6.1Astra, 6.2Astra) and Deepseek v4.1.

\bibliographystyle{abbrv}
\bibliography{reference}

\end{document}